\documentclass{article}
\usepackage[utf8]{inputenc}
\usepackage[english]{babel}
\usepackage{amssymb,amsmath,amsthm,latexsym}
\usepackage{enumerate}
\usepackage{tikz}
\usetikzlibrary{calc}
\tikzstyle{point}=[fill=black, circle, draw=black, inner sep=0.05cm]
\usepackage{caption}
\usepackage{subcaption}
\usepackage{booktabs}
\usepackage{float}
\usepackage{authblk}
\usepackage{orcidlink}
\hypersetup{colorlinks=true, allcolors=blue}
\usepackage[numbers,sort&compress]{natbib}
\usepackage{doi}

\newtheorem{theorem}{Theorem}[section]
\newtheorem{corollary}[theorem]{Corollary}
\newtheorem{definition}[theorem]{Definition}
\newtheorem{example}[theorem]{Example}
\newtheorem{lemma}[theorem]{Lemma}
\newtheorem{problem}[theorem]{Problem}
\newtheorem{proposition}[theorem]{Proposition}
\newtheorem{remark}[theorem]{Remark}

\newcommand{\cart}{\mathbin{\Box}}
\newcommand{\strp}{\boxtimes}

\DeclareMathOperator{\rad}{rad}
\DeclareMathOperator{\diam}{diam}
\DeclareMathOperator{\ecc}{ecc}

\newcommand{\svSpan}[1]{\sigma^{\boxtimes}_V(#1)}
\newcommand{\dvSpan}[1]{\sigma^{\times}_V(#1)}
\newcommand{\cvSpan}[1]{\sigma^{\Box}_V(#1)}
\newcommand{\xvSpan}[1]{\sigma^{\star}_V(#1)}

\DeclareMathOperator{\Mob}{Mob}
\DeclareMathOperator{\gp}{gp}
\newcommand{\smob}[1]{\Mob_{\sigma^{\boxtimes}_V}(#1)}
\newcommand{\dmob}[1]{\Mob_{\sigma^{\times}_V}(#1)}
\newcommand{\cmob}[1]{\Mob_{\sigma^{\Box}_V}(#1)}
\newcommand{\xmob}[1]{\Mob_{\sigma^{\star}_V}(#1)}

\newcommand{\conf}[2]{\Gamma^{#1}_{#2}}
\DeclareMathOperator{\cov}{cov}

\title{Mobile spans of graphs}

\author[1,2]{Andrej Taranenko \orcidlink{0000-0002-2438-0496}\thanks{andrej.taranenko@um.si}}

\affil[1]{Faculty of Natural Sciences and Mathematics, University of Maribor, Slovenia}
\affil[2]{Institute of Mathematics, Physics and Mechanics, Slovenia}

\date{}

\begin{document}
\maketitle

\begin{abstract}
The vertex spans of a connected graph $G$ are the largest distances that two players can keep while both visit every vertex, under three sets of movement rules. In the spirit of mobile general position and mobile mutual visibility, we introduce the mobile spans, in which every vertex has to be visited by at least one player. We prove that they lie between $\lceil \mathrm{diam}(G)/2 \rceil - 1$ and $\mathrm{rad}(G)$, that they differ by at most one, and that the mobile strong span is $1$ exactly when $\mathrm{rad}(G) = 1$. Attaching pendant paths to all vertices gives graphs whose mobile strong span is smaller than the radius. We also show that the strong vertex span exceeds each of the other two vertex spans by at most one, and that it can exceed both, which disproves a conjecture of \v{S}uba\v{s}i\'{c} and Vojkovi\'{c}.
\end{abstract}



\section{Introduction}\label{sec:intro}

Two players, Alice and Bob, walk in a connected graph $G$. How far apart can they stay at all times if together they have to accomplish a task that takes them through the whole graph? The answer depends on the task and on the way the players are allowed to move. Motivated by Lelek's span of a continuum \cite{lelek-1964-disjoint}, Bani\v{c} and Taranenko \cite{banic-2023-span} introduced the \emph{span} of a graph, in which each of the two players has to visit every vertex or to traverse every edge. They considered three sets of movement rules. Under the \emph{traditional} rules each player independently moves to a neighbour or stays in every step, under the \emph{active} rules both players move in every step, and under the \emph{lazy} rules exactly one player moves in every step. The resulting vertex parameters are the strong, the direct, and the Cartesian vertex span $\svSpan{G}$, $\dvSpan{G}$, and $\cvSpan{G}$, respectively. The names come from the main result of \cite{banic-2023-span}: each of them is the largest safety distance of a connected subgraph of the corresponding product of $G$ with itself such that both of its projections to $V(G)$ are surjective. Erceg, \v{S}uba\v{s}i\'{c}, and Vojkovi\'{c} \cite{erceg-2023-safety} gave an equivalent definition of the vertex spans through two functions that record the successive positions of the players, related the three vertex spans to each other, and determined their values for some families. Further results on spans are in \cite{dravec-2025-span1, grasic-2026-trees, subasic-2025-relation}. More than two players are considered in \cite{grasic-2026-capacities}, where the $d$-capacity of a graph is the largest number of players who can walk in the graph so that each of them visits every vertex and any two of them are at distance at least $d$ at all times.

In all these parameters every player has to visit every vertex. A weaker requirement is the basis of a recent line of research on \emph{mobile} versions of graph invariants, which was started by Klav\v{z}ar, Krishnakumar, Tuite, and Yero \cite{klavzar-2023-traversing}. A set of vertices of a graph $G$ is in \emph{general position} if no three of its vertices lie on a common shortest path, and the \emph{general position number} $\gp(G)$ is the size of a largest such set (see the survey \cite{chandran-2025-survey}). In \cite{klavzar-2023-traversing} a robot is placed on each vertex of a general position set. The robots move one at a time to unoccupied neighbours, and the occupied vertices have to be in general position after every move. The \emph{mobile general position number} $\Mob_{\gp}(G)$ is the size of a largest set from which the robots can move in this way so that every vertex of $G$ is visited by at least one robot, see also \cite{klavzar-2025-moving, shallcross-2026-torus}. The same scheme was applied to mutual-visibility sets, which gives the \emph{mobile mutual-visibility number} $\Mob_{\mu}(G)$ \cite{dettlaff-2026-mobile}, and to resolving sets \cite{camacho-2025-model}. The stronger requirement that every robot visits every vertex was proposed in \cite{klavzar-2023-traversing}. It gives the \emph{completely mobile} variants \cite{camacho-2026-completely, shallcross-2025-mobile}.

The vertex spans fit into this scheme, with a change of what is optimised. The two players are two robots, the property that they keep at all times is that their distance is at least $D$, and the parameter is the largest $D$ for which the task can be completed, not an extremal number of robots. Since each player has to visit every vertex, the vertex spans of \cite{banic-2023-span} and the capacities of \cite{grasic-2026-capacities} are completely mobile parameters in the terminology above. Shallcross, Tuite, and Vesel \cite{shallcross-2026-torus} refer to the capacities as a similar and independent direction. To our knowledge, the mobile counterparts of the vertex spans have not been studied. They are the subject of this paper. They are also natural in their own right, because in many situations it is not necessary that each player sees the whole graph. If two guards inspect a building, or two robots clean it, the task is done as soon as every room has been visited by at least one of them.

Let $\smob{G}$, the \emph{mobile strong span} of $G$, be the largest $D$ such that Alice and Bob can walk in $G$ under the traditional rules, at distance at least $D$ at all times, so that every vertex is visited by at least one of them. The \emph{mobile direct span} $\dmob{G}$ is the largest such $D$ under the active rules, and the \emph{mobile Cartesian span} $\cmob{G}$ is the largest such $D$ under the lazy rules. As in $\Mob_{\gp}(G)$ and $\Mob_{\mu}(G)$, the index names the original invariant. Here the original invariant is a vertex span, and the mobile span is obtained from it by relaxing the requirement that each player visits every vertex. The formal definitions are given in Section~\ref{sec:prelim}. They use walks and weak walks written as functions, as in \cite{erceg-2023-safety, grasic-2026-capacities}. Clearly $\svSpan{G} \le \smob{G}$. The relaxation changes the nature of the parameter: the strong vertex span of every path with at least two vertices is $1$ \cite{banic-2023-span}, whereas the mobile strong span of every tree equals its radius. Thus the two parameters can be arbitrarily far apart, as is the case for the mobile and the completely mobile versions of the general position number \cite{shallcross-2025-mobile} and of the metric dimension \cite{camacho-2026-completely}. On the other hand, the mobile strong span is not simply the radius: it always lies between $\lceil \diam(G)/2 \rceil$ and $\rad(G)$, and it can be smaller than the radius.

Three features distinguish the mobile spans from the mobile invariants above. First, the robots in \cite{camacho-2025-model, dettlaff-2026-mobile, klavzar-2023-traversing} move one at a time, as the players do under the lazy rules. The traditional and the active rules allow both players to move in the same step. For general position and mutual visibility, the effect of such moves is posed as an open problem in \cite[Problem~8.1]{shallcross-2025-mobile}. For the mobile spans we show that the values under the three sets of rules differ by at most $1$. Second, two players who do not have to visit any vertex can stay at distance $\diam(G)$, so the diameter plays the role that $\gp(G)$ plays for $\Mob_{\gp}(G)$. For all integers $a$ and $b$ with $2 \le a \le b$ there is a graph $G$ with $\Mob_{\gp}(G) = a$ and $\gp(G) = b$ \cite[Lemma~1.1]{klavzar-2023-traversing}, so $\Mob_{\gp}(G)$ has no lower bound in terms of $\gp(G)$ other than the constant $2$. In contrast, the mobile strong span and the mobile Cartesian span are at least $\lceil \diam(G)/2 \rceil$. The mobile direct span is at least $\lceil \diam(G)/2\rceil - 1$, and this weaker bound is attained. Third, a position of two players is a pair of vertices, so the mobile spans can be computed in polynomial time, whereas membership in NP is left open in \cite{dettlaff-2026-mobile} for the problem of deciding whether $\Mob_{\mu}(G) \ge k$.

After the definitions in Section~\ref{sec:prelim}, we characterise the mobile spans in Section~\ref{sec:basic} through connected subgraphs of the corresponding product of $G$ with itself, and we derive a polynomial-time algorithm for computing them. A criterion of the same kind is known for mobile mutual-visibility sets \cite[Proposition~2.3]{fresan-2026-reconfiguration}. Section~\ref{sec:bounds} relates the mobile spans to the diameter and the radius, characterises the graphs with mobile strong span $1$, and contains exact values for trees, cycles, complete multipartite graphs, and hypercubes. In Section~\ref{sec:rules} we prove that the three mobile spans of a graph differ by at most one. The same argument shows that the strong vertex span exceeds each of the other two vertex spans by at most one, and a graph of order $9$ in which it exceeds both disproves a conjecture of \v{S}uba\v{s}i\'{c} and Vojkovi\'{c} \cite{subasic-2025-relation}. Section~\ref{sec:pendant} treats graphs with pendant paths, which give the first examples of graphs whose mobile strong span is smaller than the radius. We close in Section~\ref{sec:open} with a table of the exact values and with open problems.

\section{Preliminaries}\label{sec:prelim}

All graphs in this paper are finite and simple, and unless stated otherwise they are connected. For a graph $G$ we write $n_G = |V(G)|$. The distance between vertices $u$ and $v$ of $G$ is $d_G(u,v)$, the open and the closed neighbourhood of $v$ are $N_G(v)$ and $N_G[v] = N_G(v) \cup \{v\}$, and $B_G(v,k) = \{u \in V(G) : d_G(u,v) \le k\}$ is the ball of radius $k$ around $v$. We drop the subscript when the graph is clear. The \emph{eccentricity} of $v$ is $\ecc_G(v) = \max\{d_G(v,u) : u \in V(G)\}$, the \emph{radius} is $\rad(G) = \min\{\ecc_G(v) : v \in V(G)\}$, and the \emph{diameter} is $\diam(G) = \max\{\ecc_G(v) : v \in V(G)\}$. A vertex $v$ with $\ecc_G(v) = \rad(G)$ is \emph{central}. Recall that $\rad(G) \le \diam(G) \le 2\rad(G)$, and hence $\lceil \diam(G)/2 \rceil \le \rad(G) \le \diam(G)$. A graph is \emph{self-centred} if $\rad(G) = \diam(G)$. By $P_n$, $C_n$, $K_n$, and $Q_k$ we denote the path, the cycle, and the complete graph on $n$ vertices, and the $k$-dimensional hypercube, respectively. The \emph{corona} $H \circ K_1$ of a graph $H$ is the graph obtained from $H$ by attaching a new pendant vertex to every vertex of $H$. The corona $C_n \circ K_1$ of a cycle is the \emph{sunlet graph} on $2n$ vertices, and the sunlet graph $C_3 \circ K_1$ is also called the \emph{net}. The \emph{length} of a path is its number of edges. A subset $U \subseteq V(G)$ is \emph{connected} if it induces a connected subgraph $G[U]$. We use two elementary facts repeatedly. Every ball $B_G(v,k)$ is connected, because it contains a shortest path from each of its vertices to $v$. If $U$ is connected and non-empty, then there is a closed walk in $G[U]$ through all vertices of $U$.

For graphs $G$ and $H$, the \emph{Cartesian product} $G \cart H$, the \emph{direct product} $G \times H$, and the \emph{strong product} $G \strp H$ have vertex set $V(G) \times V(H)$. Two distinct vertices $(u,v)$ and $(u',v')$ are adjacent in $G \cart H$ if $u = u'$ and $vv' \in E(H)$, or $uu' \in E(G)$ and $v = v'$. They are adjacent in $G \times H$ if $uu' \in E(G)$ and $vv' \in E(H)$, and $E(G \strp H) = E(G \cart H) \cup E(G \times H)$. The projections are $p_1(u,v) = u$ and $p_2(u,v) = v$. For background on these products, we refer to \cite{hammack-2011-handbook}.

We describe the movement of each player by a function that records the positions of the player at consecutive moments, as in \cite{erceg-2023-safety}. Since a player need not visit every vertex in this paper, such a function need not be surjective. Functions of this kind, in which a player may also stand still, were used in \cite{dravec-2025-span1}, and we follow the terminology of \cite{grasic-2026-capacities}.

\begin{definition}[{\cite{grasic-2026-capacities}}]\label{def:walks}
Let $G$ be a connected graph and $\ell$ a non-negative integer. A function $f \colon \{0, \dots, \ell\} \to V(G)$ is a \emph{weak $\ell$-walk} on $G$ if $f(i)f(i+1) \in E(G)$ or $f(i) = f(i+1)$ for each $i \in \{0, \dots, \ell-1\}$, and it is an \emph{$\ell$-walk} on $G$ if $f(i)f(i+1) \in E(G)$ for each $i \in \{0, \dots, \ell-1\}$. The \emph{distance} between functions $f, g \colon \{0, \dots, \ell\} \to V(G)$ is
\[
m_G(f,g) = \min\{d_G(f(i), g(i)) : i \in \{0, \dots, \ell\}\}.
\]
\end{definition}

The number $\ell$ is the \emph{length} of $f$, and $f(i)$ is the position of the player at moment $i$. For $i \in \{0, \dots, \ell-1\}$ we say that $f$ \emph{moves in step $i$} if $f(i)f(i+1) \in E(G)$, and that $f$ \emph{stands still in step $i$} if $f(i) = f(i+1)$. A weak $\ell$-walk $f$ on $G$ is \emph{surjective} if $f(\{0, \dots, \ell\}) = V(G)$, that is, if the player visits every vertex. The number $m_G(f,g)$ is the safety distance that the two players keep, and we also call it the \emph{safety distance} of $f$ and $g$. When the value of $\ell$ is not important, we speak of walks and of weak walks. For walks in graphs we also use the usual notation as a sequence $w_0, w_1, \dots, w_k$ of vertices.

When weak $\ell$-walks $f$ and $g$ on $G$ record the positions of the two players, the three sets of movement rules are conditions on their steps. The \emph{traditional rules} impose no further condition. Under the \emph{active rules} both $f$ and $g$ move in every step, that is, $f$ and $g$ are $\ell$-walks. Under the \emph{lazy rules} exactly one of $f$ and $g$ moves in every step while the other stands still. We associate the symbols $\strp$, $\times$, and $\cart$ with these three sets of rules, in this order, and let $\star$ stand for any of them. A pair $(f,g)$ of weak $\ell$-walks on $G$ that obeys the rules associated with $\star$ is a \emph{$\star$-pair} on $G$, and $\ell$ is its \emph{length}. Thus every $\times$-pair and every $\cart$-pair is a $\strp$-pair.

In the vertex spans each player has to visit every vertex, and in the mobile spans every vertex has to be visited by at least one player. Accordingly, a $\star$-pair $(f,g)$ of length $\ell$ on $G$ is \emph{surjective} if both $f$ and $g$ are surjective, and it is \emph{covering} if $f(\{0, \dots, \ell\}) \cup g(\{0, \dots, \ell\}) = V(G)$. Following \cite{erceg-2023-safety}, we define the vertex span $\xvSpan{G}$ of a connected graph $G$ as the maximum of $m_G(f,g)$ over all non-negative integers $\ell$ and all surjective $\star$-pairs $(f,g)$ of length $\ell$ on $G$. The vertex span for $\star = \strp$ is the \emph{strong vertex span} $\svSpan{G}$, the one for $\star = \times$ is the \emph{direct vertex span} $\dvSpan{G}$, and the one for $\star = \cart$ is the \emph{Cartesian vertex span} $\cvSpan{G}$. By Theorems~3.2, 3.3, and~3.5 of \cite{erceg-2023-safety}, the three parameters defined in this way are the vertex spans that Bani\v{c} and Taranenko introduced in \cite{banic-2023-span}. Hence the results of \cite{banic-2023-span} apply to them. The mobile spans are obtained by replacing the requirement that $f$ and $g$ are surjective with the requirement that every vertex is visited by at least one of the two players.

\begin{definition}\label{def:mobile}
Let $G$ be a connected graph and $\star \in \{\strp, \times, \cart\}$. The \emph{mobile span} of $G$ is
\[
\xmob{G} = \max\{m_G(f,g) : (f,g) \text{ is a covering $\star$-pair on } G\}.
\]
The parameters $\smob{G}$, $\dmob{G}$, and $\cmob{G}$ are the \emph{mobile strong span}, the \emph{mobile direct span}, and the \emph{mobile Cartesian span} of $G$, respectively.
\end{definition}

Thus the mobile strong, direct, and Cartesian span are the largest safety distances that two players can keep under the traditional, the active, and the lazy rules, respectively, while every vertex is visited by at least one of them. No further condition is imposed: neither $f$ nor $g$ has to be surjective, the starting positions $f(0)$ and $g(0)$ can be chosen freely, the players need not return to them, and both players may visit the same vertex at different moments. The three parameters are well defined by Proposition~\ref{prop:basic} below. Every surjective $\star$-pair is covering, and every covering $\times$-pair or $\cart$-pair is a covering $\strp$-pair.

We call a pair $(x,y) \in V(G) \times V(G)$ a \emph{state} of $G$. It records that the first player, Alice, is at $x$ and the second player, Bob, is at $y$. The \emph{distance} of a state $(x,y)$ is $d_G(x,y)$, and we say that $(x,y)$ is a state \emph{at distance} $d_G(x,y)$. For functions $f, g \colon \{0, \dots, \ell\} \to V(G)$, where $f$ records the positions of Alice and $g$ those of Bob, the state at moment $i \in \{0, \dots, \ell\}$ is $(f(i), g(i))$. For a graph $Z$ with $V(Z) \subseteq V(G) \times V(G)$ we define, as in \cite{banic-2023-span},
\[
\varepsilon_G(Z) = \min\{d_G(x,y) : (x,y) \in V(Z)\},
\]
and we let $\cov(Z) = p_1(V(Z)) \cup p_2(V(Z))$ be the set of vertices \emph{covered} by $Z$. We say that $Z$ is \emph{covering} if $\cov(Z) = V(G)$. The \emph{transpose} of a state $B = (x,y)$ is the state $B^{\top} = (y,x)$.

\begin{definition}\label{def:conf}
Let $G$ be a connected graph, $\star \in \{\strp, \times, \cart\}$, and $D \ge 0$ an integer. The \emph{configuration graph} $\conf{\star}{D}(G)$ is the subgraph of $G \star G$ induced by the states $(x,y)$ with $d_G(x,y) \ge D$.
\end{definition}

Walks in the configuration graphs and $\star$-pairs describe the same thing. If $(x_0,y_0), (x_1,y_1), \dots,\allowbreak (x_k,y_k)$ is a walk in $\conf{\star}{D}(G)$ and $f, g \colon \{0, \dots, k\} \to V(G)$ are given by $f(i) = x_i$ and $g(i) = y_i$, then $m_G(f,g) \ge D$. Since consecutive states of the walk are adjacent in $G \star G$, both $f$ and $g$ move in every step if $\star = \times$, exactly one of them moves in every step while the other stands still if $\star = \cart$, and each of them moves or stands still in every step if $\star = \strp$. Hence $(f,g)$ is a $\star$-pair of length $k$. We say that the walk \emph{covers} the set $\{x_0, \dots, x_k\} \cup \{y_0, \dots, y_k\} = f(\{0, \dots, k\}) \cup g(\{0, \dots, k\})$. Thus a walk in $\conf{\star}{D}(G)$ that covers $V(G)$ gives a covering $\star$-pair $(f,g)$ on $G$ with $m_G(f,g) \ge D$. Conversely, if $(f,g)$ is a covering $\star$-pair on $G$ with $m_G(f,g) \ge D$, say of length $\ell$, then the states $(f(0),g(0)), \dots, (f(\ell),g(\ell))$ form a walk in $\conf{\star}{D}(G)$ that covers $V(G)$, after every state that equals its predecessor has been deleted. Such states occur only for $\star = \strp$. As in \cite{erceg-2023-safety}, we often describe such a walk by the movement of Alice and Bob instead of writing down the two functions. A step in which only Alice changes her position is then a \emph{move of Alice}, and similarly for Bob.

\section{Characterisation and computation}\label{sec:basic}

We first record some basic bounds for the mobile spans, and then characterise them through connected subgraphs of $G \star G$, which gives the criterion used in most of the later proofs and a polynomial-time algorithm for computing the mobile spans.

\begin{proposition}\label{prop:basic}
Let $G$ be a connected graph and $\star \in \{\strp, \times, \cart\}$. Then $\xmob{G}$ is well defined and
\[
\xvSpan{G} \le \xmob{G} \le \rad(G).
\]
Moreover, $\dmob{G} \le \smob{G}$ and $\cmob{G} \le \smob{G}$.
\end{proposition}

\begin{proof}
Surjective $\star$-pairs on $G$ exist. If $n_G = 1$, take $f = g \colon \{0\} \to V(G)$. If $n_G \ge 2$, let $w_0, w_1, \dots, w_k = w_0$ be a closed walk through all vertices of $G$ and let $w_{k+1} = w_1$. For $\star \in \{\strp, \times\}$ the functions $f, g \colon \{0, \dots, k\} \to V(G)$ with $f(i) = w_i$ and $g(i) = w_{i+1}$ are surjective $k$-walks, and for $\star = \cart$ first Alice and then Bob walks along the closed walk while the other player waits at $w_0$. Every surjective $\star$-pair is covering, so the set of safety distances of covering $\star$-pairs on $G$ is non-empty. It is a set of integers between $0$ and $\diam(G)$, so the maximum exists and $\xmob{G}$ is well defined. Moreover, $\xvSpan{G}$ is the maximum over the surjective $\star$-pairs, which are among the covering ones, and hence $\xvSpan{G} \le \xmob{G}$.

Let $(f,g)$ be a covering $\strp$-pair of length $\ell$ on $G$ and let $c$ be a central vertex of $G$. Since $f(\{0, \dots, \ell\}) \cup g(\{0, \dots, \ell\}) = V(G)$, there is $i \in \{0, \dots, \ell\}$ with $f(i) = c$ or $g(i) = c$, and then $m_G(f,g) \le d_G(f(i),g(i)) \le \ecc_G(c) = \rad(G)$. Finally, every covering $\times$-pair or $\cart$-pair is a covering $\strp$-pair. This fact gives the upper bound for the other two sets of rules, and the last two inequalities.
\end{proof}

The bound $\xvSpan{G} \le \rad(G)$ is Lemma~2.5 of \cite{banic-2023-span} and Lemma~2.5 of \cite{erceg-2023-safety}. The proof above shows that it needs only one visit to a central vertex, by either player. The lower bound $\xvSpan{G} \le \xmob{G}$ can be far from the truth: we show in Section~\ref{sec:bounds} that $\smob{P_n} = \lfloor n/2 \rfloor$, whereas $\svSpan{P_n} = 1$ for $n \ge 2$ \cite{banic-2023-span}.

The vertex spans of \cite{banic-2023-span} are determined by the connected subgraphs $Z$ of $G \star G$ with $p_1(V(Z)) = p_2(V(Z)) = V(G)$. For mobile spans it suffices that $Z$ is covering, which means that $p_1(V(Z)) \cup p_2(V(Z)) = V(G)$.

\begin{theorem}\label{thm:product}
If $G$ is a connected graph and $\star \in \{\strp, \times, \cart\}$, then
\[
\xmob{G} = \max\bigl\{\varepsilon_G(Z) : Z \text{ is a connected covering subgraph of } G \star G\bigr\}.
\]
\end{theorem}

\begin{proof}
Let $(f,g)$ be a covering $\star$-pair on $G$, say of length $\ell$, with $m_G(f,g) = \xmob{G}$. Consecutive states $(f(i),g(i))$ and $(f(i+1),g(i+1))$ are equal or adjacent in $G \star G$. Hence the states $(f(i),g(i))$ with $i \in \{0, \dots, \ell\}$, together with the edges between consecutive distinct states, form a connected subgraph $Z$ of $G \star G$ with $\cov(Z) = f(\{0, \dots, \ell\}) \cup g(\{0, \dots, \ell\}) = V(G)$ and $\varepsilon_G(Z) = m_G(f,g)$. Hence the maximum on the right side is at least $\xmob{G}$.

Conversely, let $Z$ be a connected subgraph of $G \star G$ with $\cov(Z) = V(G)$, and let $z_0, z_1, \dots, z_\ell$ be a walk in $Z$ through all vertices of $Z$, where $\ell = 0$ if $Z$ has one vertex. Consecutive vertices of this walk are adjacent in $G \star G$, so the functions $f, g \colon \{0, \dots, \ell\} \to V(G)$ given by $f(i) = p_1(z_i)$ and $g(i) = p_2(z_i)$ form a covering $\star$-pair $(f,g)$ on $G$ with $m_G(f,g) = \varepsilon_G(Z)$.
\end{proof}

\begin{corollary}\label{cor:components}
Let $G$ be a connected graph, $\star \in \{\strp, \times, \cart\}$, and $D$ a non-negative integer. The following statements are equivalent.
\begin{enumerate}[(i)]
\item $\xmob{G} \ge D$.
\item Some component of the configuration graph $\conf{\star}{D}(G)$ is covering.
\item Some walk in $\conf{\star}{D}(G)$ covers $V(G)$.
\end{enumerate}
\end{corollary}

\begin{proof}
If (i) holds, then Theorem~\ref{thm:product} gives a connected covering subgraph $Z$ of $G \star G$ with $\varepsilon_G(Z) \ge D$. This subgraph $Z$ lies in $\conf{\star}{D}(G)$, and the component that contains it is covering, so (ii) holds. If (ii) holds, then a walk through all vertices of a covering component covers $V(G)$, so (iii) holds. If (iii) holds, then the vertices and edges of the walk form a connected covering subgraph $Z$ of $G \star G$ with $\varepsilon_G(Z) \ge D$, and (i) follows from Theorem~\ref{thm:product}.
\end{proof}

Corollary~\ref{cor:components} is our main tool. To prove $\xmob{G} \ge D$ it suffices to find a covering component as in (ii) or to describe a walk as in (iii). To prove $\xmob{G} < D$ it suffices to show that no component as in (ii) is covering, or that a walk as in (iii) cannot exist.

As in the case of the vertex spans \cite{banic-2023-span}, Corollary~\ref{cor:components} yields a polynomial-time algorithm for computing the mobile spans.

\begin{proposition}\label{prop:algorithm}
If $G$ is a connected graph with $n$ vertices and $m$ edges, where $m \ge 1$, and $\star \in \{\strp, \times, \cart\}$, then $\xmob{G}$ can be computed in time $O(m^2 \log n)$ and space $O(n^2)$.
\end{proposition}

\begin{proof}
Compute all distances of $G$ by a breadth-first search from every vertex, in time $O(nm)$, and fix $D$. The neighbours of a state $(x,y)$ in $\conf{\star}{D}(G)$ lie in $N[x] \times N[y]$, so a search of all components takes time proportional to $\sum_{x} \sum_{y} (\deg(x)+1)(\deg(y)+1) = (2m+n)^2 = O(m^2)$, because $n \le m+1$. During the search we count the vertices of $G$ that occur as a coordinate of a state of the current component, using an array that stores for each vertex the index of the last component in which it was seen. This decides statement (ii) of Corollary~\ref{cor:components} in time $O(m^2)$ and space $O(n^2)$. If $\xmob{G} \ge D$, then $\xmob{G} \ge D'$ for all $D' \le D$, and $0 \le \xmob{G} \le \rad(G) < n$ by Proposition~\ref{prop:basic}, so a binary search over $D$ needs $O(\log n)$ rounds.
\end{proof}

\section{Diameter, radius, and standard families}\label{sec:bounds}

By Proposition~\ref{prop:basic} the mobile spans are at most the radius. We begin with a lower bound of the same nature, which holds already under the lazy rules.

\begin{theorem}\label{thm:diam}
If $G$ is a connected graph, then
\[
\cmob{G} \ge \left\lceil \tfrac{1}{2}\diam(G) \right\rceil .
\]
\end{theorem}

\begin{proof}
The idea is to place the players on two vertices $a$ and $b$ at distance $\diam(G)$. Bob waits at $b$ while Alice visits everything outside the component of $b$ that remains when a suitable ball around $a$ is removed, and then Alice waits at $a$ while Bob visits that component.

Let $d = \diam(G)$ and $D = \lceil d/2 \rceil$, so $2D - 1 \le d$. We may assume $d \ge 1$. Let $a,b$ be vertices of $G$ with $d_G(a,b) = d$ and let $B_a = B_G(a, D-1)$. Since $d \ge D$, we have $b \notin B_a$. Let $C_b$ be the vertex set of the component of $G - B_a$ that contains $b$, and let $A = V(G) \setminus C_b$.

First we show that $A$ is connected and contains $a$. We have $a \in B_a \subseteq A$, and the ball $B_a$ is connected. If $C$ is the vertex set of a component of $G - B_a$, then a shortest path from a vertex of $C$ to $a$ leaves $C$ through an edge whose other end is in $B_a$. Hence $B_a \cup C$ is connected. Since $A$ is the union of $B_a$ and of all such sets $C$ other than $C_b$, the set $A$ is connected.

Next we show that $d_G(x,b) \ge D$ for every $x \in A$. If $x \in B_a$, then $d_G(x,b) \ge d_G(a,b) - d_G(a,x) \ge d - (D-1) \ge D$. Otherwise $x \notin B_a$ and $x \notin C_b$, so $x$ and $b$ lie in different components of $G - B_a$. Suppose that $d_G(x,b) \le D-1$. A shortest path from $x$ to $b$ contains a vertex $w \in B_a$, and $w \ne x$. Therefore, $d_G(w,b) \le D-2$ and $d_G(a,b) \le d_G(a,w) + d_G(w,b) \le (D-1) + (D-2) = 2D-3 < d$, a contradiction.

Moreover, $d_G(a,y) \ge D$ for every $y \in C_b$, because $y \notin B_a$.

Now consider the following walk $W$ of states, which starts at $(a,b)$. First Alice moves along a closed walk in $G[A]$ that starts and ends at $a$ and passes through all vertices of $A$, while Bob stays at $b$. Next Bob moves along a walk in $G[C_b]$ that starts at $b$ and passes through all vertices of $C_b$, while Alice stays at $a$. Exactly one player moves in every step of $W$, and by the two distance bounds all states of $W$ have distance at least $D$. Hence $W$ is a walk in $\conf{\cart}{D}(G)$, and it covers $A \cup C_b = V(G)$. By Corollary~\ref{cor:components}, $\cmob{G} \ge D$.
\end{proof}

\begin{corollary}\label{cor:sandwich}
For every connected graph $G$, the following statements hold.
\begin{enumerate}[(i)]
\item $\lceil \diam(G)/2 \rceil \le \cmob{G} \le \smob{G} \le \rad(G)$.
\item If $\rad(G) = \lceil \diam(G)/2 \rceil$, then $\cmob{G} = \smob{G} = \rad(G)$.
\item For each $\star \in \{\strp, \times, \cart\}$ we have $\xmob{G} = 0$ if and only if $n_G = 1$.
\end{enumerate}
\end{corollary}

\begin{proof}
The chain of inequalities in (i) combines Theorem~\ref{thm:diam} with Proposition~\ref{prop:basic}, and (ii) follows from (i). For (iii), if $n_G = 1$, then all three parameters are $0$. If $n_G \ge 2$, then $\diam(G) \ge 1$, so $\smob{G} \ge \cmob{G} \ge 1$. For the mobile direct span, let $w_0, w_1, \dots, w_k = w_0$ be a closed walk through all vertices of $G$, and let $w_{k+1} = w_1$. The functions $f, g \colon \{0, \dots, k\} \to V(G)$ with $f(i) = w_i$ and $g(i) = w_{i+1}$ form a covering $\times$-pair, and $d_G(f(i), g(i)) = 1$ for all $i\in\{0, \dots, k\}$, because consecutive vertices of a walk are adjacent. Hence $\dmob{G} \ge 1$.
\end{proof}

In contrast, $\cvSpan{G} = 0$ if and only if $G$ is a path \cite{banic-2023-span}. Both bounds of Corollary~\ref{cor:sandwich}(i) are attained. The upper one is attained for instance by trees, as we show next. The lower one is attained also by graphs with $\rad(G) > \lceil \diam(G)/2 \rceil$, for instance by the sunlet graph $C_4 \circ K_1$ (see Section~\ref{sec:pendant}). Corollary~\ref{cor:sandwich}(i) and~(ii) do not extend to the mobile direct span, which can be smaller than $\lceil \diam(G)/2 \rceil$ (see Example~\ref{ex:net}). The corresponding lower bound is Corollary~\ref{cor:directdiam}.

\begin{proposition}\label{cor:trees}
If $T$ is a tree, then $\smob{T} = \cmob{T} = \dmob{T} = \rad(T)$.
\end{proposition}

\begin{proof}
Let $r = \rad(T)$. It is well known that $r = \lceil \diam(T)/2 \rceil$, so $\smob{T} = \cmob{T} = r$ by Corollary~\ref{cor:sandwich}(ii). By Proposition~\ref{prop:basic}, $\dmob{T} \le r$, and it remains to prove that $\dmob{T} \ge r$. If $r \le 1$, then this holds by Corollary~\ref{cor:sandwich}(iii). Hence we may assume that $r \ge 2$. The idea is that one player alternates between two adjacent vertices far from a central vertex while the other player visits a part of $T$, and that a parity argument excludes the states in which the players would be too close.

Let $c$ be a central vertex of $T$ and write $h(v) = d_T(c,v)$. Let $b$ be a vertex with $h(b) = r$, let $B$ be the vertex set of the component of $T - c$ that contains $b$, and let $c'$ be the neighbour of $c$ in $B$. Since $\ecc_T(c') \ge r$, there is a vertex $z$ with $d_T(c',z) \ge r$. If $z \in B$, then $d_T(c',z) = h(z) - 1 \le r - 1$. Hence $z \notin B$ and $h(z) = d_T(c',z) - 1 \ge r - 1$. Let $a$ be the vertex with $h(a) = r - 1$ on the path from $c$ to $z$, and let $a'$ and $b'$ be the neighbours of $a$ and $b$ on the paths to $c$. Thus $h(a') = r - 2$, $h(b') = r - 1$, and $a, a' \notin B$.

The two ends of every edge of $T$ have values of $h$ that differ by exactly $1$. Hence the parity of $h(x) + h(y)$ is the same for all states $(x,y)$ of a walk in $T \times T$. We describe such a walk that starts at $(c,b)$, so $h(x) + h(y) - r$ is even in all its states.

First Alice walks from $c$ through all vertices of $V(T) \setminus B$ and ends at $a$, while Bob alternates between $b$ and $b'$. This is possible because $V(T) \setminus B$ is connected. If Alice is at $x \notin B$, then the path from $x$ to $b$ passes through $c$, so $d_T(x,b) = h(x) + r \ge r$ and $d_T(x,b') = h(x) + r - 1$. The second distance is at least $r$ unless $x = c$. If $x = c$, then $h(x) = 0$, so the value of $h$ at the position of Bob has the parity of $r$, and Bob is at $b$.

Next Bob walks from his position through all vertices of $B$, while Alice alternates between $a$ and $a'$. If Bob is at $y \in B$, then $h(y) \ge 1$ and the paths from $y$ to $a$ and to $a'$ pass through $c$, so $d_T(a,y) = r - 1 + h(y) \ge r$ and $d_T(a',y) = r - 2 + h(y)$. The second distance is at least $r$ unless $h(y) = 1$. If $h(y) = 1$, then the value of $h$ at the position of Alice has the parity of $r - 1$, and Alice is at $a$.

Both players move in every step, all states have distance at least $r$, and the walk covers $V(T)$. Hence $\dmob{T} \ge r$ by Corollary~\ref{cor:components}.
\end{proof}

Every path is a tree, and $\rad(P_n) = \lfloor n/2 \rfloor$. Hence Proposition~\ref{cor:trees} gives the mobile spans of paths.

\begin{corollary}\label{cor:paths}
If $n$ is a positive integer, then
\[
\smob{P_n} = \cmob{P_n} = \dmob{P_n} = \left\lfloor \tfrac{n}{2} \right\rfloor .
\]
\end{corollary}

The strong vertex span of a tree is in general much smaller than its radius. It is determined in \cite{grasic-2026-trees}, and for instance the perfect binary tree of height $h > 1$ has all three vertex spans equal to $h-1$ \cite[Theorem~5.6]{erceg-2023-safety}, while its mobile strong span is $h$.

The next theorem characterises the graphs with mobile strong span $1$.

\begin{theorem}\label{thm:one}
A connected graph $G$ satisfies $\smob{G} = 1$ if and only if $\rad(G) = 1$.
\end{theorem}

\begin{proof}
If $\rad(G) = 1$, then $\smob{G} = 1$ by Corollary~\ref{cor:sandwich}(ii), and if $\rad(G) = 0$, then $\smob{G} = 0$ by Proposition~\ref{prop:basic}. Hence it suffices to show that $\rad(G) \ge 2$ implies $\smob{G} \ge 2$, that is, by Corollary~\ref{cor:components}, that some component of $\conf{\strp}{2}(G)$ is covering. The idea is to take a component that covers as many vertices as possible. If it misses a vertex, then it misses a vertex $v$ that is adjacent to a covered vertex, and we show that $v$ is then adjacent to all covered vertices. A state $(v,z)$ with $d_G(v,z) = 2$ then lies in a component that covers more, a contradiction.

Let $\rad(G) \ge 2$ and write $\Gamma = \conf{\strp}{2}(G)$. Its states are the pairs of distinct non-adjacent vertices, and $\Gamma$ has at least one state. Let $Z$ be a component of $\Gamma$ for which $|\cov(Z)|$ is maximum, and suppose that $\cov(Z) \ne V(G)$. Since $G$ is connected, there is a vertex $v \notin \cov(Z)$ with a neighbour in $\cov(Z)$.

Call a state $(x,y)$ of $Z$ \emph{good} if both $x$ and $y$ are adjacent to $v$ and $N[x] \cup N[y] \subseteq N[v]$.

\emph{Claim 1. If $(x,y) \in V(Z)$ and one of $x,y$ is adjacent to $v$, then $(x,y)$ is good.} By symmetry, we may assume that $x$ is adjacent to $v$. For every $y' \in N[y]$ the state $(v,y')$ is adjacent to $(x,y)$ in $G \strp G$. It does not belong to $Z$, because $v \notin \cov(Z)$. Since $Z$ is a component of $\Gamma$, this pair is not a state of $\Gamma$, that is, $d_G(v,y') \le 1$. Hence $N[y] \subseteq N[v]$. Since $y \in N[y]$, we have $y \in N[v]$, and $y \ne v$ because $v \notin \cov(Z)$. Therefore $y$ is adjacent to $v$. Exchanging the roles of $x$ and $y$, we obtain $N[x] \subseteq N[v]$.

\emph{Claim 2. Every state of $Z$ is good.} By the choice of $v$ and by Claim~1 some state of $Z$ is good. We show that every state of $Z$ that is adjacent to a good state is good. If $(x,y)$ is good and $(x',y') \in V(Z)$ is adjacent to it, then $x' \in N[x] \subseteq N[v]$ and $x' \ne v$, so $x'$ is adjacent to $v$, and $(x',y')$ is good by Claim~1. Since $Z$ is connected, all its states are good.

Every $s \in \cov(Z)$ is a coordinate of some state of $Z$. Hence Claim~2 gives $\cov(Z) \subseteq N(v)$ and $N[s] \subseteq N[v]$ for every $s \in \cov(Z)$. Since $\ecc_G(v) \ge \rad(G) \ge 2$, there is a vertex $z$ with $d_G(v,z) = 2$. Then $z \notin N[v]$, so $z \notin N[s]$ and $d_G(s,z) \ge 2$ for every $s \in \cov(Z)$. Thus $(v,z)$ and all $(s,z)$ with $s \in \cov(Z)$ are states of $\Gamma$. For each such $s$ the states $(s,z)$ and $(v,z)$ are adjacent in $G \strp G$, because they agree in the second coordinate and $s$ is adjacent to $v$, and hence they are adjacent in $\Gamma$. The component $Z'$ of $\Gamma$ that contains $(v,z)$ therefore satisfies $\cov(Z') \supseteq \cov(Z) \cup \{v\}$, which contradicts the choice of $Z$. Hence $Z$ is covering and $\smob{G} \ge 2$ by Corollary~\ref{cor:components}.
\end{proof}

Theorem~\ref{thm:one} implies that the mobile strong span of every graph of radius at most $2$ is equal to its radius. Indeed, if $\rad(G) \le 1$, then $\smob{G} = \rad(G)$ by Corollary~\ref{cor:sandwich}(ii). If $\rad(G) = 2$, then $\smob{G} \ne 1$ by Theorem~\ref{thm:one} and $\smob{G} \ge 1$ by Corollary~\ref{cor:sandwich}(i), so $\smob{G} \ge 2$, and $\smob{G} \le 2$ by Proposition~\ref{prop:basic}.

\begin{corollary}\label{cor:radtwo}
If $G$ is a connected graph with $\rad(G) \le 2$, then $\smob{G} = \rad(G)$.
\end{corollary}

A complete multipartite graph with at least two parts has radius $1$ if some part is a single vertex, and radius $2$ otherwise. Hence Corollary~\ref{cor:radtwo} gives its mobile strong span.

\begin{corollary}\label{cor:multistrong}
A complete multipartite graph $G$ with at least two parts satisfies $\smob{G} = 1$ if some part is a single vertex, and $\smob{G} = 2$ otherwise.
\end{corollary}

The complete graph $K_n$ with $n \ge 2$ is the complete multipartite graph with $n$ parts that are single vertices, so $\smob{K_n} = 1$.

Theorem~\ref{thm:one} is a statement about the mobile strong span, and it does not carry over in three directions. First, it fails for the other two mobile spans. Under the lazy rules every move from a state of $\conf{\cart}{2}(C_4)$ leads to a state at distance $1$, so $\conf{\cart}{2}(C_4)$ has no edges and $\cmob{C_4} = 1$, although $\rad(C_4) = 2$. For the mobile direct span see Example~\ref{ex:net}. Hence Corollary~\ref{cor:radtwo} has no counterpart for these two mobile spans either. Second, it does not extend to larger values of the mobile strong span: we shall see in Section~\ref{sec:pendant} that $\rad(G) \ge 3$ does not imply $\smob{G} \ge 3$. Third, it has no counterpart for the strong vertex span: every non-trivial connected interval graph has strong vertex span $1$ \cite{dravec-2025-span1}, and so has every path with at least two vertices \cite{banic-2023-span}.

The example of $C_4 = K_{2,2}$ extends to all complete multipartite graphs, for which the other two mobile spans are easily determined.

\begin{proposition}\label{prop:multipartite}
Let $G = K_{n_1, \dots, n_k}$ be a complete multipartite graph with $k \ge 2$ parts. If $n_i = 1$ for some $i \in \{1, \dots, k\}$, then $\dmob{G} = \cmob{G} = 1$. If $n_i \ge 2$ for all $i \in \{1, \dots, k\}$, then $\dmob{G} = 2$ and $\cmob{G} = 1$.
\end{proposition}

\begin{proof}
If some part is a single vertex, then $\rad(G) = 1$ and both values are $1$ by Proposition~\ref{prop:basic} and Corollary~\ref{cor:sandwich}(ii) and~(iii).

Suppose now that every part has at least two vertices. Then $\rad(G) = 2$, and two distinct vertices are at distance $2$ if they lie in the same part and at distance $1$ otherwise. Hence for each $\star \in \{\strp, \times, \cart\}$ the states of $\conf{\star}{2}(G)$ are the pairs $(x,y)$ of distinct vertices of a common part, which we call the \emph{part of the state} $(x,y)$.

Consider first the lazy rules, and let $(x,y)$ be a state of $\conf{\cart}{2}(G)$. Every neighbour $x'$ of $x$ lies outside the part of $(x,y)$, so $x'$ is adjacent to $y$, and $(x',y)$ is not a state of $\conf{\cart}{2}(G)$. By symmetry the same holds for $(x,y')$ with $y'$ a neighbour of $y$. Hence $\conf{\cart}{2}(G)$ has no edges, and each of its components covers two of the $n_G \ge 4$ vertices. Thus $\cmob{G} \le 1$ by Corollary~\ref{cor:components}, and equality holds by Corollary~\ref{cor:sandwich}(i).

Consider now the active rules. If $(x,y)$ and $(x',y')$ are states of $\conf{\times}{2}(G)$ with different parts, then $x$ is adjacent to $x'$ and $y$ is adjacent to $y'$, so the two states are adjacent in $G \times G$. Since there are at least two parts and every part is the part of some state, any two states with the same part have a common neighbour, and $\conf{\times}{2}(G)$ is connected. It is covering, because every vertex $x$ is a coordinate of a state $(x,y)$, where $y$ is another vertex of the part of $x$. Hence $\dmob{G} \ge 2$ by Corollary~\ref{cor:components}, and $\dmob{G} \le 2$ by Proposition~\ref{prop:basic}.
\end{proof}

We close this section with graphs, such as cycles and hypercubes, that have an automorphism moving every vertex far.

\begin{lemma}\label{lem:auto}
Let $G$ be a connected graph with $n_G \ge 2$, let $\varphi$ be an automorphism of $G$, and let $D = \min\{d_G(v, \varphi(v)) : v \in V(G)\}$. Then the following statements hold.
\begin{enumerate}[(i)]
\item $\dvSpan{G} \ge D$, and hence each of $\svSpan{G}$, $\dmob{G}$, and $\smob{G}$ is at least $D$.
\item If $D = \rad(G)$, then $\dvSpan{G} = \svSpan{G} = \dmob{G} = \smob{G} = \rad(G)$.
\item $\cvSpan{G} \ge D - 1$, and hence $\cmob{G} \ge D - 1$.
\end{enumerate}
\end{lemma}

\begin{proof}
Let $w_0, w_1, \dots, w_\ell$ be a walk through all vertices of $G$, and let $f, g \colon \{0, \dots, \ell\} \to V(G)$ be given by $f(i) = w_i$ and $g(i) = \varphi(w_i)$. Both functions are surjective and move in every step, because $\varphi$ is a bijection that preserves adjacency. Thus $f$ and $g$ are surjective $\ell$-walks on $G$, and $m_G(f,g) \ge D$. Hence $\dvSpan{G} \ge D$. Every $\ell$-walk is a weak $\ell$-walk, so $\svSpan{G} \ge D$ as well. The remaining inequalities of (i) and statement (ii) follow from $\svSpan{G} \le \smob{G} \le \rad(G)$ and $\dvSpan{G} \le \dmob{G} \le \smob{G}$ (see Proposition~\ref{prop:basic}).

For (iii), replace each step from $(w_i, \varphi(w_i))$ to $(w_{i+1}, \varphi(w_{i+1}))$ by two steps through the state $(w_{i+1}, \varphi(w_i))$, so that Alice moves first and Bob follows. Since $\varphi(w_i)$ and $\varphi(w_{i+1})$ are adjacent, we have $d_G(w_{i+1}, \varphi(w_i)) \ge d_G(w_{i+1}, \varphi(w_{i+1})) - 1 \ge D - 1$. The resulting functions form a surjective $\cart$-pair with safety distance at least $D - 1$. Hence $\cvSpan{G} \ge D - 1$, and $\cmob{G} \ge \cvSpan{G}$ by Proposition~\ref{prop:basic}.
\end{proof}

If the automorphism in Lemma~\ref{lem:auto} moves every vertex to distance $\diam(G)$, then (iii) gives $\cmob{G} \ge \diam(G) - 1$. The next lemma shows that for bipartite graphs this is the exact value.

\begin{lemma}\label{lem:bip}
If $G$ is a connected bipartite graph with $n_G \ge 3$, then $\cmob{G} \le \diam(G) - 1$.
\end{lemma}

\begin{proof}
If $x, y, y'$ are vertices with $yy' \in E(G)$, then $|d_G(x,y) - d_G(x,y')| \le 1$, and the two distances have different parity because $y$ and $y'$ lie in different colour classes. Hence they differ by exactly $1$. Thus the two ends of every edge of $G \cart G$ are states with different distances, and $\conf{\cart}{\diam(G)}(G)$, all of whose states have distance exactly $\diam(G)$, has no edges. Each of its components covers at most two vertices, and the claim follows from Corollary~\ref{cor:components}.
\end{proof}

Since $\cmob{G} \le \rad(G)$, this bound is of interest only for self-centred graphs, where it says that the mobile Cartesian span is smaller than the radius. The other two mobile spans satisfy no such bound, as Propositions~\ref{prop:cycles} and~\ref{prop:cube} show. Cycles and hypercubes are self-centred, and each of them has an automorphism that moves every vertex to distance $\diam(G)$. We now determine their mobile spans.

\begin{proposition}\label{prop:cycles}
If $n$ is an integer with $n \ge 3$, then
\[
\smob{C_n} = \dmob{C_n} = \left\lfloor \tfrac{n}{2} \right\rfloor
\qquad\text{and}\qquad
\cmob{C_n} = \left\lfloor \tfrac{n-1}{2} \right\rfloor .
\]
\end{proposition}

\begin{proof}
Let $V(C_n) = \{0, 1, \dots, n-1\}$, where $i$ is adjacent to $i+1$ for all $i \in \{0, 1, \dots, n-1\}$ and the vertices are taken modulo $n$. Let $k = \lfloor n/2 \rfloor = \rad(C_n) = \diam(C_n)$. The rotation $i \mapsto i+k$ is an automorphism that moves every vertex to distance $k$, so $\smob{C_n} = \dmob{C_n} = k$ by Lemma~\ref{lem:auto}(ii).

If $n = 2k+1$, then $d_{C_n}(i, i+k) = d_{C_n}(i, i+k+1) = k$ for every $i \in \{0, 1, \dots, n-1\}$. The sequence of states $(0,k), (0,k+1), (1,k+1), (1,k+2), (2,k+2), \dots, (n-1, k-1)$, in which Bob and Alice alternately advance by one, is a walk in $\conf{\cart}{k}(C_n)$ that covers $V(C_n)$. Hence $\cmob{C_n} \ge k$ by Corollary~\ref{cor:components}, and $\cmob{C_n} \le \rad(C_n) = k$ by Proposition~\ref{prop:basic}.

If $n = 2k$, then $\cmob{C_n} \le k-1$ by Lemma~\ref{lem:bip} and $\cmob{C_n} \ge k-1$ by Lemma~\ref{lem:auto}(iii), applied to the rotation above.
\end{proof}

Thus the three mobile spans of an odd cycle are equal, and the mobile Cartesian span of an even cycle is one less than its mobile strong span and its mobile direct span.

\begin{proposition}\label{prop:cube}
If $k$ is a positive integer, then $\smob{Q_k} = \dmob{Q_k} = k$. Moreover, $\cmob{Q_1} = 1$, and $\cmob{Q_k} = k-1$ if $k \ge 2$.
\end{proposition}

\begin{proof}
We have $\rad(Q_k) = \diam(Q_k) = k$, and the map that complements all coordinates is an automorphism that moves every vertex to distance $k$. The first claim follows from Lemma~\ref{lem:auto}(ii). For $k \ge 2$ the graph $Q_k$ is bipartite with at least four vertices, so $\cmob{Q_k} \le k-1$ by Lemma~\ref{lem:bip}, and $\cmob{Q_k} \ge k-1$ by Lemma~\ref{lem:auto}(iii). Finally, $\cmob{Q_1} = 1$ by Corollary~\ref{cor:sandwich}(ii).
\end{proof}

For the cycles $C_n$ with $n \ge 6$ and the hypercubes $Q_k$ with $k \ge 2$, the bounds $\svSpan{G} \ge \rad(G)$ and $\dvSpan{G} \ge \rad(G)$ also follow from the notion of $D$-friendly graphs introduced in \cite{banic-2023-span}.

\section{The movement rules and vertex spans}\label{sec:rules}

For the vertex spans it is known that $|\dvSpan{G} - \cvSpan{G}| \le 1$ \cite[Theorem~4.2]{erceg-2023-safety} and that $\max\{\dvSpan{G}, \allowbreak \cvSpan{G}\} \le \svSpan{G} \le \max\{\dvSpan{G}, \cvSpan{G}\} + 1$ \cite[Corollary~4.11]{subasic-2025-relation}. For the mobile spans all three parameters lie in an interval of length one. The main step is Lemma~\ref{lem:change}, which changes a walk of states under the traditional rules into walks under the other two sets of rules. For the lazy rules we use the construction from the first part of the proof of \cite[Theorem~4.2]{erceg-2023-safety}, in which a simultaneous move is replaced by a move of one player followed by a move of the other. We used a special case of it in the proof of Lemma~\ref{lem:auto}(iii). For the active rules, the corresponding inequality for vertex spans is \cite[Corollary~4.9]{subasic-2025-relation}. Its proof moves a player who stands still one step ahead along their own walk. We use the same idea, but we give a complete proof, because we need the additional property that each player visits every vertex that this player visits in the given walk.

\begin{lemma}\label{lem:change}
Let $G$ be a connected graph with $n_G \ge 2$, and let $W$ be a walk $(x_0,y_0), \dots, (x_\ell,y_\ell)$ in $G \strp G$. Then there exist a walk in $G \cart G$ and a walk in $G \times G$, each of which has the following properties.
\begin{enumerate}[(i)]
\item Each state of the walk is a state of $W$ or is adjacent in $G \cart G$ to a state of $W$.
\item Each of the vertices $x_0, \dots, x_\ell$ is the first coordinate, and each of the vertices $y_0, \dots, y_\ell$ is the second coordinate, of some state of the walk.
\end{enumerate}
\end{lemma}

\begin{proof}
The idea is as follows. For the walk in $G \cart G$ we replace every simultaneous move by a move of Alice followed by a move of Bob. For the walk in $G \times G$ we let Alice move forwards and backwards along the sequence of her positions, and Bob along the sequence of his, so that a state is described by a pair of indices. Since both players move in every step, both indices change by one, and only index pairs with an even sum can be used. We show that the pairs with an even sum that lie on or next to the pairs of $W$ suffice.

We first construct a walk in $G \cart G$ with properties (i) and (ii). For every $t \in \{0, \dots, \ell-1\}$ with $x_{t+1} \ne x_t$ and $y_{t+1} \ne y_t$, insert the state $(x_{t+1}, y_t)$ between $(x_t,y_t)$ and $(x_{t+1},y_{t+1})$. In the new sequence, consecutive states differ in exactly one coordinate, by an edge of $G$. Hence it is a walk in $G \cart G$. Since $y_t$ and $y_{t+1}$ are adjacent, every inserted state $(x_{t+1}, y_t)$ is adjacent in $G \cart G$ to the state $(x_{t+1},y_{t+1})$, so (i) holds. The new sequence contains all states of $W$, so (ii) holds as well.

We now construct a walk in $G \times G$ with properties (i) and (ii). Let $\ell_1$ be the number of steps in which Alice moves, that is, the number of indices $t \in \{0, \dots, \ell-1\}$ with $x_{t+1} \ne x_t$. Let $u_0, u_1, \dots, u_{\ell_1}$ be the sequence obtained from $x_0, \dots, x_\ell$ by deleting every term that equals its predecessor. Define $\alpha \colon \{0, \dots, \ell\} \to \{0, \dots, \ell_1\}$ by $\alpha(0) = 0$ and, for all $t \in \{0, \dots, \ell-1\}$, by
\[
\alpha(t+1) =
\begin{cases}
\alpha(t) + 1, & \text{if } x_{t+1} \ne x_t,\\
\alpha(t), & \text{if } x_{t+1} = x_t.
\end{cases}
\]
Thus $\alpha(t)$ is the number of steps among the first $t$ in which Alice moves. Hence $\alpha$ is surjective, $x_t = u_{\alpha(t)}$ for all $t \in \{0, \dots, \ell\}$, and $u_iu_{i+1} \in E(G)$ for all $i \in \{0, \dots, \ell_1-1\}$. Define the number $\ell_2$ of steps in which Bob moves, the sequence $v_0, \dots, v_{\ell_2}$, and $\beta \colon \{0, \dots, \ell\} \to \{0, \dots, \ell_2\}$ in the same way from $y_0, \dots, y_\ell$. Then $\beta$ is surjective, $y_t = v_{\beta(t)}$ for all $t \in \{0, \dots, \ell\}$, and $v_jv_{j+1} \in E(G)$ for all $j \in \{0, \dots, \ell_2-1\}$. If $\ell_1 = 0$, then Alice's sequence consists of $u_0$ alone. In this case we choose a neighbour of $u_0$ and denote it by $u_1$. Similarly, if $\ell_2 = 0$, we choose a neighbour of $v_0$ and denote it by $v_1$. Such neighbours exist because $G$ is connected and $n_G \ge 2$. This ensures that each player has an edge to move along under the active rules, even if that player never moves in $W$. Thus $u_0, u_1, \dots, u_{\max\{\ell_1,1\}}$ and $v_0, v_1, \dots, v_{\max\{\ell_2,1\}}$ are walks in $G$.

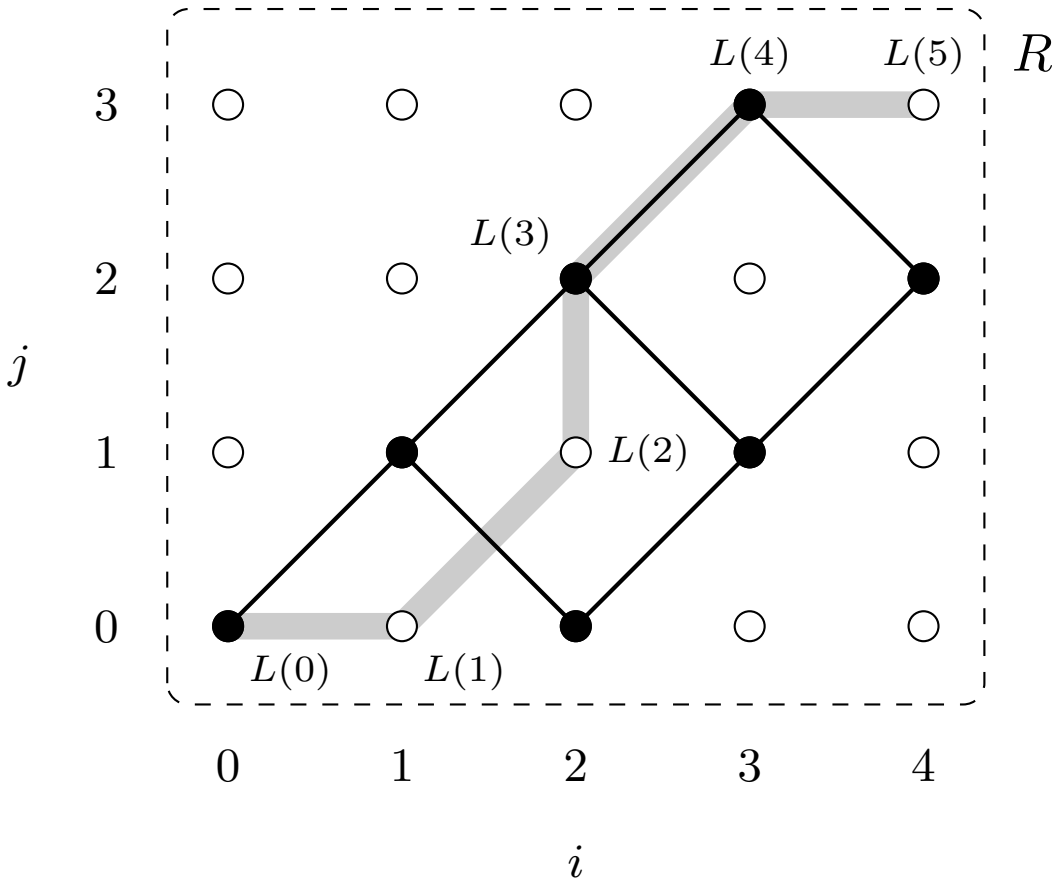
\begin{figure}[ht]
\centering
\begin{tikzpicture}[scale=1.15]
\draw[dashed, rounded corners=4pt] (-0.35,-0.45) rectangle (4.35,3.55);
\node[anchor=west] at (4.4,3.3) {$R$};
\draw[line width=5pt, black!20, line cap=round, line join=round]
  (0,0)--(1,0)--(2,1)--(2,2)--(3,3)--(4,3);
\foreach \i in {0,...,4} {
  \foreach \j in {0,...,3} {
    \node[circle, draw=black, fill=white, inner sep=0.07cm] at (\i,\j) {};
  }
}
\draw[thick] (0,0)--(1,1)--(2,0)--(3,1)--(2,2)--(1,1);
\draw[thick] (3,1)--(4,2)--(3,3)--(2,2);
\foreach \p in {(0,0),(2,0),(1,1),(3,1),(2,2),(4,2),(3,3)} {
  \node[circle, draw=black, fill=black, inner sep=0.07cm] at \p {};
}
\node[anchor=north west, inner sep=1pt] at (0.08,-0.12) {\scriptsize $L(0)$};
\node[anchor=north west, inner sep=1pt] at (1.08,-0.12) {\scriptsize $L(1)$};
\node[anchor=west, inner sep=1pt] at (2.14,1.0) {\scriptsize $L(2)$};
\node[anchor=south east, inner sep=1pt] at (1.9,2.1) {\scriptsize $L(3)$};
\node[anchor=south, inner sep=1pt] at (3,3.14) {\scriptsize $L(4)$};
\node[anchor=south, inner sep=1pt] at (4,3.14) {\scriptsize $L(5)$};
\foreach \i in {0,...,4} { \node at (\i,-0.8) {\small $\i$}; }
\foreach \j in {0,...,3} { \node at (-0.7,\j) {\small $\j$}; }
\node at (2,-1.35) {\small $i$};
\node at (-1.2,1.5) {\small $j$};
\end{tikzpicture}
\caption{The cells of $R$ and the cells $L(0), \dots, L(5)$ in an example with $\ell = 5$, $\ell_1 = 4$, and $\ell_2 = 3$.}\label{fig:cells}
\end{figure}

Let $R = \{0, \dots, \max\{\ell_1,1\}\} \times \{0, \dots, \max\{\ell_2,1\}\}$. We call the elements of $R$ \emph{cells}, and for $t \in \{0, \dots, \ell\}$ we let $L(t) = (\alpha(t), \beta(t)) \in R$ be the \emph{location} of $W$ at moment $t$. Thus $(u_{\alpha(t)}, v_{\beta(t)}) = (x_t,y_t)$ for all $t \in \{0, \dots, \ell\}$. Moreover, $L(t+1) - L(t) \in \{(1,0), (0,1), (1,1)\}$ for all $t \in \{0, \dots, \ell-1\}$, because consecutive states of a walk are distinct. Figure~\ref{fig:cells} shows an example: a cell $(i,j)$ stands for the state $(u_i, v_j)$, in which Alice is at the $i$-th vertex of her walk and Bob at the $j$-th vertex of his. The grey band joins the cells $L(0), L(1), \dots, L(\ell)$ of $W$. In each step it moves one cell to the right if only Alice moves, one cell up if only Bob moves, and one cell diagonally if both move.

Call a cell $(i,j) \in R$ \emph{even} if $i+j$ is even, and \emph{odd} otherwise. For $t \in \{0, \dots, \ell\}$ let $C(t)$ be the set of even cells $(i,j) \in R$ with $|i - \alpha(t)| + |j - \beta(t)| \le 1$, that is, the even cells among $L(t)$ and the cells of $R$ that differ from $L(t)$ by $1$ in exactly one coordinate. Let $C$ be the union of the sets $C(t)$. Let $K$ be the graph with vertex set $C$ in which two cells $(i,j)$ and $(i',j')$ are adjacent if $|i-i'| = |j-j'| = 1$, that is, if both coordinates differ by exactly $1$. Thus an edge of $K$ joins two cells of $C$ that are diagonal neighbours in $R$, and it corresponds to a step in which Alice moves along an edge of her walk and Bob along an edge of his. In Figure~\ref{fig:cells} the cells of $C$ are black, and the lines between them are the edges of $K$.

\emph{Claim 1. For every $t \in \{0, \dots, \ell\}$ the set $C(t)$ is non-empty and connected in $K$.} If $L(t)$ is even, then $C(t) = \{L(t)\}$. If $L(t) = (i_0,j_0)$ is odd, then
\[
C(t) = \{(i_0-1, j_0),\, (i_0+1, j_0),\, (i_0, j_0-1),\, (i_0, j_0+1)\} \cap R .
\]
At least one of the cells $(i_0-1, j_0)$ and $(i_0+1, j_0)$ lies in $R$ because $\max\{\ell_1,1\} \ge 1$, and at least one of the cells $(i_0, j_0-1)$ and $(i_0, j_0+1)$ lies in $R$ because $\max\{\ell_2,1\} \ge 1$. Hence $C(t)$ is non-empty. Every cell of $C(t)$ that differs from $L(t)$ in the first coordinate is adjacent in $K$ to every cell of $C(t)$ that differs from $L(t)$ in the second coordinate. Hence $C(t)$ is connected.

\emph{Claim 2. $K$ is connected.} By Claim~1 it suffices to show that $C(t) \cup C(t+1)$ is connected for every $t \in \{0, \dots, \ell-1\}$. If $L(t+1) - L(t) \in \{(1,0),(0,1)\}$, then one of the cells $L(t)$ and $L(t+1)$ is even and the other is odd, and the even one belongs to both $C(t)$ and $C(t+1)$. If $L(t+1) - L(t) = (1,1)$ and both cells are even, then $C(t) = \{L(t)\}$ and $C(t+1) = \{L(t+1)\}$, and $L(t)$ and $L(t+1)$ are adjacent in $K$. If $L(t+1) - L(t) = (1,1)$ and both cells are odd, say $L(t) = (i_0,j_0)$, then the even cell $(i_0+1, j_0) \in R$ belongs to $C(t) \cap C(t+1)$.

\emph{Claim 3. Every $i \in \{0, \dots, \ell_1\}$ is the first coordinate, and every $j \in \{0, \dots, \ell_2\}$ the second coordinate, of some cell of $C$.} Given $i$, there is $t \in \{0, \dots, \ell\}$ with $\alpha(t) = i$, because $\alpha$ is surjective. If $L(t)$ is even, then $L(t) \in C$. Otherwise, at least one of the cells $(i, \beta(t) - 1)$ and $(i, \beta(t) + 1)$ lies in $R$, and every such cell belongs to $C(t)$. The argument for $j$ is symmetric.

By Claim~2 there is a walk $c_0, c_1, \dots, c_{\ell'}$ in $K$ through all cells of $C$, and we write $c_k = (i_k,j_k)$. Consider the states $(u_{i_k}, v_{j_k})$ with $k \in \{0, \dots, \ell'\}$, in the order of increasing $k$. In every step both indices change by exactly one, so both players move along an edge of $G$, and consecutive states are adjacent in $G \times G$. Hence these states form a walk in $G \times G$. Every cell $c_k$ lies in $C(t)$ for some $t \in \{0, \dots, \ell\}$. If $c_k = L(t)$, then $(u_{i_k}, v_{j_k}) = (x_t,y_t)$. Otherwise, either $u_{i_k} = x_t$ and $v_{j_k}$ is adjacent to $y_t$, or $u_{i_k}$ is adjacent to $x_t$ and $v_{j_k} = y_t$, so $(u_{i_k}, v_{j_k})$ is adjacent to $(x_t,y_t)$ in $G \cart G$. Hence the walk has property (i). By Claim~3 its first coordinates include $u_0, \dots, u_{\ell_1}$, which are the vertices $x_0, \dots, x_\ell$, and its second coordinates include $v_0, \dots, v_{\ell_2}$, which are the vertices $y_0, \dots, y_\ell$. Hence it has property (ii).
\end{proof}

\begin{theorem}\label{thm:rules}
If $G$ is a connected graph, then
\begin{align*}
\smob{G} - 1 &\le \cmob{G} \le \smob{G},\\
\smob{G} - 1 &\le \dmob{G} \le \smob{G}.
\end{align*}
\end{theorem}

\begin{proof}
The upper bounds hold by Proposition~\ref{prop:basic}. If $n_G = 1$, then $\smob{G} \le \rad(G) = 0$ by Proposition~\ref{prop:basic}, and the lower bounds hold because mobile spans are non-negative. Hence we may assume that $n_G \ge 2$. Let $D = \smob{G}$. By Corollary~\ref{cor:components}(iii), there is a walk $W$ in $\conf{\strp}{D}(G)$ that covers $V(G)$. We apply Lemma~\ref{lem:change} to $W$ and obtain a walk in $G \cart G$ and a walk in $G \times G$. A state that is adjacent in $G \cart G$ to a state at distance at least $D$ is at distance at least $D-1$. By Lemma~\ref{lem:change}(i), every state of either walk is a state of $W$ or is adjacent in $G \cart G$ to a state of $W$, so all states of both walks have distance at least $D-1$. Hence the first walk is a walk in $\conf{\cart}{D-1}(G)$ and the second one is a walk in $\conf{\times}{D-1}(G)$. By Lemma~\ref{lem:change}(ii), every vertex covered by $W$ is covered by each of the two walks, so each of them covers $V(G)$. Hence $\cmob{G} \ge D-1$ and $\dmob{G} \ge D-1$ by Corollary~\ref{cor:components}(iii).
\end{proof}

By Theorem~\ref{thm:rules}, the mobile Cartesian span and the mobile direct span of $G$ are each equal to $\smob{G}$ or to $\smob{G} - 1$. Hence
\[
|\dmob{G} - \cmob{G}| \le 1 .
\]

Theorem~\ref{thm:rules} also gives a lower bound for the mobile direct span that corresponds to Theorem~\ref{thm:diam}. Since $\dmob{G} \ge \smob{G} - 1$ by Theorem~\ref{thm:rules} and $\smob{G} \ge \lceil \diam(G)/2 \rceil$ by Corollary~\ref{cor:sandwich}(i), we obtain the following bound.

\begin{corollary}\label{cor:directdiam}
If $G$ is a connected graph, then
\[
\dmob{G} \ge \left\lceil \tfrac{1}{2}\diam(G) \right\rceil - 1 .
\]
\end{corollary}

The walks of Lemma~\ref{lem:change} keep the set of vertices visited by each player, or enlarge it. The lemma therefore gives the same inequalities for the vertex spans.

\begin{corollary}\label{cor:vrules}
If $G$ is a connected graph, then
\[
\svSpan{G} \le \min\{\dvSpan{G}, \cvSpan{G}\} + 1 .
\]
\end{corollary}

\begin{proof}
If $n_G = 1$, then $\svSpan{G} \le \smob{G} \le \rad(G) = 0$ by Proposition~\ref{prop:basic}, and the inequality holds. Hence we may assume that $n_G \ge 2$. Let $D = \svSpan{G}$, and let $(f,g)$ be a surjective $\strp$-pair on $G$ with $m_G(f,g) = D$, say of length $\ell$. After every state that equals its predecessor has been deleted, the states $(f(0),g(0)), \dots,\allowbreak (f(\ell),g(\ell))$ form a walk in $\conf{\strp}{D}(G)$ in which every vertex of $G$ occurs as a first coordinate and as a second coordinate. As in the proof of Theorem~\ref{thm:rules}, Lemma~\ref{lem:change} gives a walk in $\conf{\cart}{D-1}(G)$ and a walk in $\conf{\times}{D-1}(G)$, and by Lemma~\ref{lem:change}(ii) every vertex of $G$ occurs in each of them as a first coordinate and as a second coordinate. The corresponding $\cart$-pair and $\times$-pair are therefore surjective, and their safety distances are at least $D-1$. Hence $\cvSpan{G} \ge D-1$ and $\dvSpan{G} \ge D-1$.
\end{proof}

The inequality $\dvSpan{G} \ge \svSpan{G} - 1$ is \cite[Corollary~4.9]{subasic-2025-relation}. Corollary~\ref{cor:vrules} improves the upper bound $\max\{\dvSpan{G}, \cvSpan{G}\} + 1$ of \cite[Corollary~4.11]{subasic-2025-relation}. Together with $|\dvSpan{G} - \cvSpan{G}| \le 1$ \cite[Theorem~4.2]{erceg-2023-safety}, it shows that $\svSpan{G} = \max\{\dvSpan{G}, \cvSpan{G}\}$ whenever $\dvSpan{G} \ne \cvSpan{G}$.

All four combinations allowed by Theorem~\ref{thm:rules} occur. By Proposition~\ref{prop:cycles}, the three mobile spans of an odd cycle are equal, and every even cycle $C_{2k}$ with $k \ge 2$ satisfies $\cmob{C_{2k}} = k-1$ and $\dmob{C_{2k}} = \smob{C_{2k}} = k$. The next example has $\dmob{G} < \cmob{G} = \smob{G}$, and in Proposition~\ref{prop:G9} we give a graph in which both the mobile direct span and the mobile Cartesian span are smaller than the mobile strong span.

\begin{example}\label{ex:net}
Consider the net $C_3 \circ K_1$, that is, the triangle with a pendant vertex attached to each of its vertices. The net satisfies $\rad(C_3 \circ K_1) = 2$ and $\diam(C_3 \circ K_1) = 3$, so $\cmob{C_3 \circ K_1} = \smob{C_3 \circ K_1} = 2$ by Corollary~\ref{cor:sandwich}(i). On the other hand, $\dmob{C_3 \circ K_1} = 1$ by the case $n = 3$ of Proposition~\ref{prop:sunletactive} below. The vertex spans behave in the same way: $\dvSpan{C_3 \circ K_1} = 1$ and $\cvSpan{C_3 \circ K_1} = 2$ \cite[Theorem~5.4]{erceg-2023-safety}.
\end{example}

The net is the first member of an infinite family: every sunlet graph $C_n \circ K_1$ with $n$ odd satisfies $\dmob{G} < \cmob{G} = \smob{G}$ (see Proposition~\ref{prop:sunletactive} and the paragraph after its proof). The net attains the bound of Corollary~\ref{cor:directdiam}, because $\diam(C_3 \circ K_1) = 3$ and $\dmob{C_3 \circ K_1} = 1$.

\begin{figure}[ht]
\centering
\begin{subfigure}[b]{0.36\textwidth}
\centering
\begin{tikzpicture}[scale=0.9]
\path (0,-3.75) (0,3.75);
\foreach \i in {0,...,5} {
  \node[point] (h\i) at ({90-60*\i}:2.2) {};
  \node at ({90-60*\i}:2.65) {$h_{\i}$};
}
\foreach \i in {0,2,4} {
  \node[point] (t\i) at ({90-60*\i}:0.9) {};
}
\node at ({90-60*0+38}:0.95) {$t_0$};
\node at ({90-60*2+38}:0.95) {$t_2$};
\node at ({90-60*4+38}:0.95) {$t_4$};
\draw (h0)--(h1)--(h2)--(h3)--(h4)--(h5)--(h0);
\draw (t0)--(t2)--(t4)--(t0);
\draw (t0)--(h0) (t2)--(h2) (t4)--(h4);
\end{tikzpicture}
\caption{The graph $G_9$.}\label{fig:G9}
\end{subfigure}\hfill
\begin{subfigure}[b]{0.62\textwidth}
\centering
\begin{tikzpicture}[scale=0.9]
\foreach \i in {0,...,5} {
  \node[point] (A\i) at ({90-60*\i}:1.9) {};
  \node[point] (P\i) at ({90-60*\i}:3.1) {};
}
\draw[red, thick] (A0)--(A1)--(A2)--(A3)--(A4)--(A5)--(A0);
\foreach \i in {0,...,5} { \draw[blue, thick, densely dashed] (A\i)--(P\i); }
\foreach \i in {0,...,5} { \node[point] at ({90-60*\i}:1.9) {}; \node[point] at ({90-60*\i}:3.1) {}; }
\node[anchor=north] at ($(A0)+(0,-0.3)$) {\scriptsize $(h_0,h_3)$};
\node[anchor=east] at ($(A1)+(-0.1,-0.12)$) {\scriptsize $(h_1,h_4)$};
\node[anchor=east] at ($(A2)+(-0.1,0.12)$) {\scriptsize $(h_2,h_5)$};
\node[anchor=south] at ($(A3)+(0,0.3)$) {\scriptsize $(h_3,h_0)$};
\node[anchor=west] at ($(A4)+(0.1,0.12)$) {\scriptsize $(h_4,h_1)$};
\node[anchor=west] at ($(A5)+(0.1,-0.12)$) {\scriptsize $(h_5,h_2)$};
\node[anchor=south] at ($(P0)+(0,0.05)$) {\scriptsize $(t_0,h_3)$};
\node[anchor=west] at ($(P1)+(0.05,0.05)$) {\scriptsize $(h_1,t_4)$};
\node[anchor=west] at ($(P2)+(0.05,-0.05)$) {\scriptsize $(t_2,h_5)$};
\node[anchor=north] at ($(P3)+(0,-0.05)$) {\scriptsize $(h_3,t_0)$};
\node[anchor=east] at ($(P4)+(-0.05,-0.05)$) {\scriptsize $(t_4,h_1)$};
\node[anchor=east] at ($(P5)+(-0.05,0.05)$) {\scriptsize $(h_5,t_2)$};
\end{tikzpicture}
\caption{The states at distance $3$.}\label{fig:G9conf}
\end{subfigure}
\caption{The graph $G_9$ and its states at distance $3$.}\label{fig:G9both}
\end{figure}
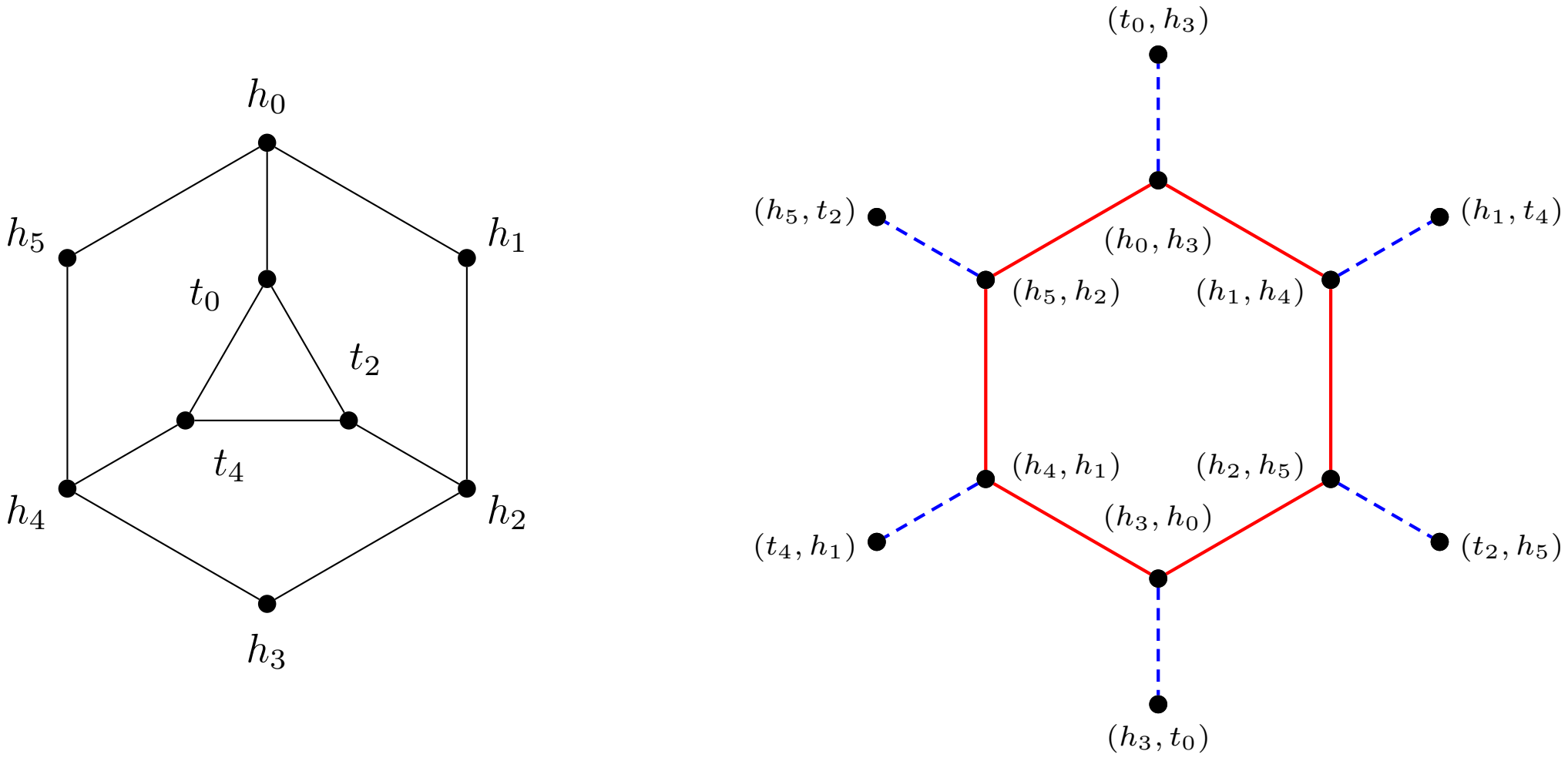

We now give a graph in which both the mobile direct span and the mobile Cartesian span are smaller than the mobile strong span. Let $G_9$ be the graph of order $9$ shown in Figure~\ref{fig:G9}. It consists of a $6$-cycle $h_0h_1 \dots h_5$, a triangle $t_0t_2t_4$, and the edges $t_ih_i$ for $i \in \{0,2,4\}$.

\begin{proposition}\label{prop:G9}
The graph $G_9$ has radius and diameter $3$, and $\smob{G_9} = \svSpan{G_9} = 3$. The other four parameters are smaller: $\dmob{G_9} = \cmob{G_9} = \dvSpan{G_9} = \cvSpan{G_9} = 2$.
\end{proposition}

\begin{proof}
Indices of the vertices $h_i$ and of the states $A_i$ defined below are taken modulo $6$. It is easy to verify that $\rad(G_9) = \diam(G_9) = 3$, and that the pairs of vertices at distance $3$ are $h_i, h_{i+3}$ for $i \in \{0,1,2\}$ and $t_i, h_{i+3}$ for $i \in \{0,2,4\}$. Hence the states at distance $3$ are
\begin{align*}
A_i &= (h_i, h_{i+3}) && \text{for all } i \in \{0, 1, \dots, 5\},\\
B_i &= (t_i, h_{i+3}) \ \text{ and } \ B_i^{\top} = (h_{i+3}, t_i) && \text{for all } i \in \{0,2,4\}.
\end{align*}
Two of these states are adjacent in $G_9 \strp G_9$ exactly in the following cases.
\begin{itemize}
    \item $(h_i, h_{i+3})$ and $(h_{i+1}, h_{i+4})$, that is, $A_i$ and $A_{i+1}$, for $i \in \{0, 1, \dots, 5\}$. The two states differ in both coordinates.
    \item $(h_i, h_{i+3})$ and $(t_i, h_{i+3})$, that is, $A_i$ and $B_i$, and also their transposes $(h_{i+3}, h_i)$ and $(h_{i+3}, t_i)$, that is, $A_{i+3}$ and $B_i^{\top}$, for $i \in \{0,2,4\}$. In each of these pairs the two states differ in exactly one coordinate, which is $h_i$ in one state and $t_i$ in the other.
\end{itemize}
There are no other adjacencies, because for each $i \in \{0,2,4\}$ the vertex $h_i$ is the only vertex of the $6$-cycle in $N[t_i]$, and two vertices $h_i$ and $h_j$ are adjacent only if $j = i \pm 1$.

Figure~\ref{fig:G9conf} shows the states at distance $3$ and their adjacencies. The solid red edges join states that differ in both coordinates, so they are the edges of $\conf{\times}{3}(G_9)$. The dashed blue edges join states that differ in exactly one coordinate, so they are the edges of $\conf{\cart}{3}(G_9)$. All edges together are the edges of $\conf{\strp}{3}(G_9)$.

Consequently, $\conf{\strp}{3}(G_9)$ consists of the cycle $A_0A_1 \dots A_5$ and one pendant state at each $A_i$. It is connected, and every vertex of $G_9$ occurs in it as a first coordinate and as a second coordinate. A walk through all its states therefore gives a surjective $\strp$-pair with safety distance $3$, so $\svSpan{G_9} \ge 3$. On the other hand, $\svSpan{G_9} \le \smob{G_9} \le \rad(G_9) = 3$ by Proposition~\ref{prop:basic}. Hence $\svSpan{G_9} = \smob{G_9} = 3$.

In $\conf{\times}{3}(G_9)$ two states are adjacent only if they differ in both coordinates, so its edges are the edges of the cycle $A_0A_1 \dots A_5$. Its components are this cycle, which covers only $\{h_0, \dots, h_5\}$, and six isolated states. In $\conf{\cart}{3}(G_9)$ two states are adjacent only if they differ in exactly one coordinate, so its edges are the six pendant edges. It is a perfect matching, and each component covers three vertices. Thus neither has a covering component, and $\dmob{G_9} \le 2$ and $\cmob{G_9} \le 2$ by Corollary~\ref{cor:components}. Equality holds by Theorem~\ref{thm:rules}. Finally, $2 = \svSpan{G_9} - 1 \le \dvSpan{G_9} \le \dmob{G_9} = 2$ by Corollary~\ref{cor:vrules} and Proposition~\ref{prop:basic}, and in the same way $\cvSpan{G_9} = 2$.
\end{proof}

\begin{corollary}\label{cor:conjecture}
There is a connected graph $G$ with $\svSpan{G} > \max\{\dvSpan{G}, \cvSpan{G}\}$.
\end{corollary}

\begin{proof}
By Proposition~\ref{prop:G9}, $\svSpan{G_9} = 3 > 2 = \dvSpan{G_9} = \cvSpan{G_9}$.
\end{proof}

Corollary~\ref{cor:conjecture} disproves the conjecture of \v{S}uba\v{s}i\'{c} and Vojkovi\'{c} \cite[Section~5]{subasic-2025-relation} that every graph $G$ satisfies $\svSpan{G} = \max\{\dvSpan{G}, \cvSpan{G}\}$. By Corollary~\ref{cor:vrules}, every graph $G$ with $\svSpan{G} > \max\{\dvSpan{G}, \cvSpan{G}\}$ satisfies $\dvSpan{G} = \cvSpan{G} = \svSpan{G} - 1$, as $G_9$ does.

\begin{remark}\label{rem:conjecture}
The graph $G_9$ has the smallest possible order among the connected graphs with $\svSpan{G} > \max\{\dvSpan{G}, \cvSpan{G}\}$, and also among those with $\smob{G} > \max\{\dmob{G}, \cmob{G}\}$. That is, no connected graph with fewer than nine vertices has either property. We verified this by computer. We generated all connected graphs of order at most $8$ with the program \texttt{geng} from the \texttt{nauty} package \cite{mckay-2014-practical}. There are $1$, $1$, $2$, $6$, $21$, $112$, $853$, and $11117$ such graphs of order $1, \dots, 8$, respectively. For each of these graphs and each $\star \in \{\strp, \times, \cart\}$ we searched the components of the configuration graphs $\conf{\star}{D}(G)$ for all $D \in \{0, \dots, \rad(G)\}$. By Corollary~\ref{cor:components}, the mobile span $\xmob{G}$ is the largest $D$ for which some component is covering, and by the main result of \cite{banic-2023-span}, the vertex span $\xvSpan{G}$ is the largest $D$ for which both projections of some component are equal to $V(G)$. None of these graphs satisfies $\svSpan{G} > \max\{\dvSpan{G}, \cvSpan{G}\}$, and none satisfies $\smob{G} > \max\{\dmob{G}, \cmob{G}\}$.
\end{remark}

\section{Graphs with pendant paths}\label{sec:pendant}

In this section we start from a connected graph $H$ and attach a pendant path of the same length to every vertex. We determine the mobile strong span and the mobile Cartesian span of the resulting graph, and obtain the first examples of graphs whose mobile strong span is smaller than the radius.

Let $H$ be a connected graph and let $\ell$ be a positive integer. We denote by $H^{+\ell}$ the graph obtained from $H$ by attaching a pendant path of length $\ell$ to every vertex, that is, the rooted product \cite{godsil-1978-new} of $H$ and the path $P_{\ell+1}$ rooted at an end vertex. Formally,
\[
V(H^{+\ell}) = \{(c,t) : c \in V(H),\ t \in \{0,\dots,\ell\}\},
\]
where $(c,t)$ is adjacent to $(c,t+1)$ for all $c \in V(H)$ and $t \in \{0,\dots,\ell-1\}$, and $(c,0)$ is adjacent to $(c',0)$ whenever $cc' \in E(H)$. We call $c$ the \emph{base} and $t$ the \emph{height} of the vertex $(c,t)$, and $(c,\ell)$ the \emph{tip} over $c$. For $\ell = 1$ this graph is the corona $H \circ K_1$. Every path joining vertices with different bases passes through the vertices of height $0$ over both bases, so
\begin{equation}\label{eq:penddist}
d_{H^{+\ell}}\bigl((c,t),(c',t')\bigr) =
\begin{cases}
|t - t'|, & \text{if } c = c',\\
t + t' + d_H(c,c'), & \text{if } c \ne c'.
\end{cases}
\end{equation}
If $n_H \ge 2$, then every vertex $c$ of $H$ has $\ecc_H(c) \ge 1$. By \eqref{eq:penddist}, a vertex farthest from $(c,t)$ is $(c',\ell)$, where $c'$ is a vertex of $H$ farthest from $c$, so $\ecc_{H^{+\ell}}(c,t) = t + \ell + \ecc_H(c)$. Taking the minimum and the maximum over all $c \in V(H)$ and $t \in \{0,\dots,\ell\}$ gives
\begin{equation}\label{eq:pendrad}
\rad(H^{+\ell}) = \rad(H) + \ell \qquad\text{and}\qquad \diam(H^{+\ell}) = \diam(H) + 2\ell .
\end{equation}

The following theorem shows that the mobile strong span of $H^{+\ell}$ is determined by the mobile Cartesian span of $H$, and not by its mobile strong span.

\begin{theorem}\label{thm:pendant}
If $H$ is a connected graph with $n_H \ge 2$ and $\ell$ is a positive integer, then
\[
\smob{H^{+\ell}} = \cmob{H^{+\ell}} = \cmob{H} + \ell .
\]
\end{theorem}

\begin{proof}
The idea is the following. For the lower bound we lift a lazy walk of states of $H$: the player who does not move waits at a tip, and the other one descends, makes a move in $H$, and climbs again. For the upper bound we project a walk of states of $H^{+\ell}$ to the bases. A base can change only at height $0$, and there \eqref{eq:penddist} forces the two bases to be far apart in $H$.

Let $D_H = \cmob{H}$. By Corollary~\ref{cor:sandwich}(iii), $D_H \ge 1$.

We first prove that $\cmob{H^{+\ell}} \ge D_H + \ell$. Let $(a_0,b_0), \dots, (a_N,b_N)$ be a walk in $\conf{\cart}{D_H}(H)$ that covers $V(H)$. Since all states of $\conf{\cart}{D_H}(H)$ have distance at least $D_H \ge 1$, we have $d_H(a_k,b_k) \ge D_H$ and $a_k \ne b_k$ for all $k \in \{0,\dots,N\}$. For every $k \in \{0,\dots,N\}$ let $T_k = \bigl((a_k,\ell),(b_k,\ell)\bigr)$ be the state of $H^{+\ell}$ in which both players are at the tips over $a_k$ and $b_k$. We describe a walk $W$ of states of $H^{+\ell}$ that passes through $T_0, T_1, \dots, T_N$ in this order. At $T_k$, first Alice descends from $(a_k,\ell)$ to $(a_k,0)$ and climbs back, and then Bob descends from $(b_k,\ell)$ to $(b_k,0)$ and climbs back. To pass from $T_k$ to $T_{k+1}$ when $a_{k+1} \ne a_k$ and $b_{k+1} = b_k$, Alice descends to $(a_k,0)$, moves to $(a_{k+1},0)$, and climbs to $(a_{k+1},\ell)$. When $b_{k+1} \ne b_k$ and $a_{k+1} = a_k$, Bob does the same. Exactly one player moves in every step of $W$. The states of $W$ have two properties. First, in every state one player is at a tip and the other is at some height $t \in \{0,\dots,\ell\}$, because a player leaves a tip only when the other player is at a tip. Second, in every state the bases of Alice and Bob are $a_k$ and $b_k$ for some $k \in \{0,\dots,N\}$. Indeed, a base changes only in a step from $(a_k,0)$ to $(a_{k+1},0)$ or from $(b_k,0)$ to $(b_{k+1},0)$, and in such a step the other player has the same base in $T_k$ and in $T_{k+1}$. Hence the two bases are those of $T_k$ before the step and those of $T_{k+1}$ after it. Since $a_k \ne b_k$, \eqref{eq:penddist} shows that the distance of the state is $\ell + t + d_H(a_k,b_k)$, which is at least $\ell + D_H$ because $t \ge 0$ and $d_H(a_k,b_k) \ge D_H$. Hence $W$ is a walk in $\conf{\cart}{D_H+\ell}(H^{+\ell})$. Every vertex of $H$ is $a_k$ or $b_k$ for some $k \in \{0,\dots,N\}$, and at $T_k$ Alice visits all vertices with base $a_k$ and Bob visits all vertices with base $b_k$. Hence $W$ covers $V(H^{+\ell})$, and $\cmob{H^{+\ell}} \ge D_H + \ell$ by Corollary~\ref{cor:components}.

Next, we prove that $\smob{H^{+\ell}} \le D_H + \ell$. Let $D = \smob{H^{+\ell}}$ and $D' = D - \ell$. Since $\smob{H^{+\ell}} \ge \cmob{H^{+\ell}}$ by Proposition~\ref{prop:basic} and $\cmob{H^{+\ell}} \ge D_H + \ell$ by the first part of this proof, we have $D' \ge D_H \ge 1$. We show that $\cmob{H} \ge D'$. Let $(X_0,Y_0), \dots, (X_N,Y_N)$ be a walk in $\conf{\strp}{D}(H^{+\ell})$ that covers $V(H^{+\ell})$, and write $X_k = (a_k,s_k)$ and $Y_k = (b_k,t_k)$ for every $k \in \{0,\dots,N\}$. Since $(X_k,Y_k)$ is a state of $\conf{\strp}{D}(H^{+\ell})$, we have $d_{H^{+\ell}}(X_k,Y_k) \ge D$. If $a_k = b_k$, then $d_{H^{+\ell}}(X_k,Y_k) = |s_k - t_k| \le \ell$ by \eqref{eq:penddist}, which is impossible because $D = \ell + D' > \ell$. Hence $a_k \ne b_k$, and \eqref{eq:penddist} gives
\begin{equation}\label{eq:pendstar}
d_{H^{+\ell}}(X_k,Y_k) = s_k + t_k + d_H(a_k,b_k) \ge D = \ell + D' \qquad \text{for all } k \in \{0,\dots,N\}.
\end{equation}

Let $K$ be the set of all $k \in \{0,\dots,N\}$ with $s_k = 0$ or $t_k = 0$, that is, the moments at which at least one player is at height $0$. We need two properties of $K$. First, $d_H(a_k,b_k) \ge D'$ for every $k \in K$: one of $s_k$, $t_k$ is $0$ and the other is at most $\ell$, so this follows from \eqref{eq:pendstar}. Second, if $(a_{k+1},b_{k+1}) \ne (a_k,b_k)$ for some $k \in \{0,\dots,N-1\}$, then $k \in K$ and $k+1 \in K$. Indeed, since $X_k$ and $X_{k+1}$ are equal or adjacent in $H^{+\ell}$, we have $a_{k+1} = a_k$, or $a_ka_{k+1} \in E(H)$ and $s_k = s_{k+1} = 0$. The same holds for Bob with $b_k$ and $t_k$.

Let $k_1 < \dots < k_m$ be the elements of $K$ and consider the sequence $(a_{k_1},b_{k_1}), \dots,\allowbreak (a_{k_m},b_{k_m})$ of states of $H$. By the first property, all its states have distance at least $D'$. Let $i \in \{1,\dots,m-1\}$. By the second property, the states $(a_{k_i},b_{k_i})$ and $(a_{k_{i+1}},b_{k_{i+1}})$ are equal unless $k_{i+1} = k_i + 1$, and then each coordinate stays the same or changes along an edge of $H$. Suppose that both coordinates change. Then $s_{k_i} = t_{k_i} = 0$, so $d_H(a_{k_i},b_{k_i}) \ge \ell + D' \ge D' + 1$ by \eqref{eq:pendstar}, and therefore $d_H(a_{k_{i+1}},b_{k_i}) \ge D'$ because $a_{k_i}$ and $a_{k_{i+1}}$ are adjacent in $H$. In this case we insert the state $(a_{k_{i+1}},b_{k_i})$ between the two. After deleting every state that equals its predecessor, we obtain a walk in $\conf{\cart}{D'}(H)$. It covers $V(H)$: for every $c \in V(H)$ the vertex $(c,0)$ of $H^{+\ell}$ is visited by some player at some moment $k$, and then $k \in K$ and $c = a_k$ or $c = b_k$. By Corollary~\ref{cor:components}, $D_H = \cmob{H} \ge D' = D - \ell$. Hence $\smob{H^{+\ell}} = D \le D_H + \ell$.

Together with the first part, $D_H + \ell \le \cmob{H^{+\ell}} \le \smob{H^{+\ell}} \le D_H + \ell$, which proves the theorem.
\end{proof}

Theorem~\ref{thm:pendant} has several consequences. Since $H^{+1}$ is the corona $H \circ K_1$, its case $\ell = 1$ gives $\smob{H \circ K_1} = \cmob{H} + 1$ for every connected graph $H$ with $n_H \ge 2$. For cycles, Proposition~\ref{prop:cycles} gives $\cmob{C_{2k}} = k - 1$ and $\cmob{C_{2k+1}} = k$, and \eqref{eq:pendrad} gives $\rad(C_n^{+\ell}) = \lfloor n/2 \rfloor + \ell$. Hence the theorem determines the mobile strong span of $C_n^{+\ell}$ and shows that it equals the radius exactly when $n$ is odd. For $\ell = 1$ the two cases combine into one formula for the sunlet graph $C_n \circ K_1$: its mobile strong span is $k = \lceil n/2 \rceil$ if $n = 2k$, and $k + 1 = \lceil n/2 \rceil$ if $n = 2k+1$. The mobile Cartesian span has the same value in each case, so we state these consequences for both parameters.

\begin{corollary}\label{cor:corona}
For each $\star \in \{\strp, \cart\}$ the following statements hold.
\begin{enumerate}[(i)]
\item If $H$ is a connected graph with $n_H \ge 2$, then $\xmob{H \circ K_1} = \cmob{H} + 1$.
\item If $k$ and $\ell$ are integers with $k \ge 2$ and $\ell \ge 1$, then $\xmob{C_{2k}^{+\ell}} = k + \ell - 1 = \rad(C_{2k}^{+\ell}) - 1$.
\item If $k$ and $\ell$ are positive integers, then $\xmob{C_{2k+1}^{+\ell}} = k + \ell = \rad(C_{2k+1}^{+\ell})$.
\item If $n$ is an integer with $n \ge 3$, then the sunlet graph $C_n \circ K_1$ satisfies $\xmob{C_n \circ K_1} = \lceil n/2 \rceil$.
\end{enumerate}
\end{corollary}

The strong vertex span of the sunlet graph is also $\lceil n/2 \rceil$ \cite[Theorem~5.4]{erceg-2023-safety}, so $\smob{G} = \svSpan{G}$ for sunlet graphs. The sunlet graph $C_4 \circ K_1$ has radius $3$ and mobile strong span $2$.

Theorem~\ref{thm:pendant} has two further consequences. First, $\smob{H^{+\ell}} = \cmob{H^{+\ell}}$, so for the graphs $H^{+\ell}$ the traditional and the lazy movement rules give the same value, although $\smob{H}$ and $\cmob{H}$ may differ. Second, Theorem~\ref{thm:pendant} and \eqref{eq:pendrad} give
\[
\rad(H^{+\ell}) - \smob{H^{+\ell}} = \rad(H) - \cmob{H} .
\]
Hence $\smob{H^{+\ell}} < \rad(H^{+\ell})$ if and only if $\cmob{H} < \rad(H)$. For example, if $H$ is bipartite and self-centred with $n_H \ge 3$, then $\cmob{H} \le \rad(H) - 1$ by Lemma~\ref{lem:bip}, and therefore $\smob{H^{+\ell}} \le \rad(H^{+\ell}) - 1$.

For the mobile direct span the situation depends on $H$. By Theorems~\ref{thm:rules} and~\ref{thm:pendant}, $\dmob{H^{+\ell}}$ is equal to $\cmob{H} + \ell - 1$ or to $\cmob{H} + \ell$. Both values occur already for cycles and $\ell = 1$: by the next proposition, the sunlet graph $C_n \circ K_1$ attains the larger value if $n$ is even and the smaller value if $n$ is odd.

\begin{proposition}\label{prop:sunletactive}
If $n$ is an integer with $n \ge 3$, then $\dmob{C_n \circ K_1} = \lfloor n/2 \rfloor$.
\end{proposition}

\begin{proof}
The lower bound comes from a rotation. For odd $n$ we show, as in the proof of \cite[Theorem~5.4]{erceg-2023-safety}, that every component of the configuration graph at distance $\lceil n/2 \rceil$ has at most two states.

Let $G = C_n \circ K_1$ and $k = \lfloor n/2 \rfloor$. We denote the vertices of the cycle by $v_i$ with $i \in \{0, 1, \dots, n-1\}$, where $v_i$ is adjacent to $v_{i+1}$ and indices are taken modulo $n$, and the pendant vertex attached to $v_i$ by $u_i$. Let $d_{C_n}(i,j)$ be the distance between $v_i$ and $v_j$ in the cycle. By \eqref{eq:penddist}, for $i \ne j$,
\[
d(v_i,v_j) = d_{C_n}(i,j) \le k, \qquad d(u_i,v_j) = 1 + d_{C_n}(i,j), \qquad d(u_i,u_j) = 2 + d_{C_n}(i,j).
\]
The map given by $v_i \mapsto v_{i+k}$ and $u_i \mapsto u_{i+k}$ is an automorphism of $G$ that moves every vertex to distance at least $k$. Hence $\dmob{G} \ge k$ by Lemma~\ref{lem:auto}(i). If $n$ is even, then $\dmob{G} \le \smob{G} = k$ by Proposition~\ref{prop:basic} and Corollary~\ref{cor:corona}(iv).

Let $n = 2k+1$ and consider $\conf{\times}{k+1}(G)$. Two vertices of the cycle are at distance at most $k$, so in every state at least one player is at a pendant vertex. A state $(u_i,u_j)$ is isolated, because from it both players can only move to the cycle. If $(u_i,v_j)$ is a state, then $d_{C_n}(i,j) = k$. Alice can only move to $v_i$, and Bob has to move to a neighbour of $v_j$ at distance at least $k+1$ from $v_i$. This neighbour is not on the cycle, so it is $u_j$, and indeed $d(v_i,u_j) = k+1$. By symmetry, the only neighbour of a state $(v_i,u_j)$ is $(u_i,v_j)$. Hence every component of $\conf{\times}{k+1}(G)$ has at most two states and covers at most four of the $2n \ge 6$ vertices. Thus $\dmob{G} \le k$ by Corollary~\ref{cor:components}.
\end{proof}

If $n$ is odd, say $n = 2k+1$, then the sunlet graph $G = C_n \circ K_1$ has $\cmob{G} = \smob{G} = k+1$ by Corollary~\ref{cor:corona}(iv), so Proposition~\ref{prop:sunletactive} gives $\dmob{G} < \cmob{G} = \smob{G}$. Together, Corollary~\ref{cor:corona}(iv) and Proposition~\ref{prop:sunletactive} determine the three mobile spans of all sunlet graphs. The same values are known for the vertex spans: $\dvSpan{C_n \circ K_1} = \lfloor n/2 \rfloor$ and $\cvSpan{C_n \circ K_1} = \svSpan{C_n \circ K_1} = \lceil n/2 \rceil$ \cite[Theorem~5.4]{erceg-2023-safety}.

\section{Concluding remarks and open problems}\label{sec:open}

Table~\ref{tab:values} collects the exact values obtained in this paper. The values for trees and paths are proved in Proposition~\ref{cor:trees} and Corollary~\ref{cor:paths}, those for cycles in Proposition~\ref{prop:cycles}, and those for complete graphs in Corollary~\ref{cor:sandwich}(ii) and~(iii). The two rows for complete multipartite graphs come from Corollary~\ref{cor:multistrong} and Proposition~\ref{prop:multipartite}, and the row for hypercubes from Proposition~\ref{prop:cube}. The values for $H^{+\ell}$ are given by Theorems~\ref{thm:pendant} and~\ref{thm:rules}, and those for the sunlet graphs by Corollary~\ref{cor:corona}(iv) and Proposition~\ref{prop:sunletactive}.

\begin{table}[H]
\centering
\small
\setlength{\tabcolsep}{5pt}
\begin{tabular}{llll}
\toprule
graph $G$ & $\smob{G}$ & $\cmob{G}$ & $\dmob{G}$\\
\midrule
tree $T$ & $\rad(T)$ & $\rad(T)$ & $\rad(T)$\\
$P_n$, $n \ge 1$ & $\lfloor n/2 \rfloor$ & $\lfloor n/2 \rfloor$ & $\lfloor n/2 \rfloor$\\
$C_n$, $n \ge 3$ & $\lfloor n/2 \rfloor$ & $\lfloor (n-1)/2 \rfloor$ & $\lfloor n/2 \rfloor$\\
$K_n$, $n \ge 2$ & $1$ & $1$ & $1$\\
$K_{n_1,\dots,n_k}$, $k \ge 2$, some $n_i = 1$ & $1$ & $1$ & $1$\\
$K_{n_1,\dots,n_k}$, $k \ge 2$, all $n_i \ge 2$ & $2$ & $1$ & $2$\\
$Q_k$, $k \ge 2$ & $k$ & $k-1$ & $k$\\
$H^{+\ell}$, $n_H \ge 2$, $\ell \ge 1$ & $\cmob{H} + \ell$ & $\cmob{H} + \ell$ & \begin{tabular}[t]{@{}l@{}}$\cmob{H} + \ell - 1$ or\\$\cmob{H} + \ell$\end{tabular}\\
$C_n \circ K_1$, $n \ge 3$ & $\lceil n/2 \rceil$ & $\lceil n/2 \rceil$ & $\lfloor n/2 \rfloor$\\
\bottomrule
\end{tabular}
\caption{Exact values of the mobile strong span, the mobile Cartesian span, and the mobile direct span. For $H^{+\ell}$ the mobile direct span is one of the two values shown.}\label{tab:values}
\end{table}

For the mobile strong span the general picture is
\[
\max\Bigl\{\svSpan{G},\ \left\lceil \tfrac{1}{2}\diam(G) \right\rceil\Bigr\} \le \smob{G} \le \rad(G).
\]
The two lower bounds can be far from the truth (see Propositions~\ref{cor:trees} and~\ref{prop:cycles}), and the upper bound is not always attained (Corollary~\ref{cor:corona}(ii)). Every lower bound for the strong vertex span is a lower bound for the mobile strong span. For instance, a connected graph $G$ with a cycle and with girth $g(G)$ satisfies $\smob{G} \ge \svSpan{G} \ge \lfloor g(G)/2 \rfloor$ by \cite[Theorem~2.2]{dravec-2025-span1}. For the other two mobile spans we have $\lceil \diam(G)/2 \rceil \le \cmob{G} \le \rad(G)$ by Corollary~\ref{cor:sandwich}(i), and $\lceil \diam(G)/2 \rceil - 1 \le \dmob{G} \le \rad(G)$ by Corollary~\ref{cor:directdiam} and Proposition~\ref{prop:basic}.

We conclude the paper with a list of open problems.

\begin{problem}\label{prob:rad}
Characterise the connected graphs $G$ with $\smob{G} = \rad(G)$.
\end{problem}

This class contains all graphs whose radius equals $\lceil \diam(G)/2 \rceil$ (Corollary~\ref{cor:sandwich}(ii)), all graphs of radius at most $2$ (Corollary~\ref{cor:radtwo}), and all graphs with an automorphism that moves every vertex to distance $\rad(G)$ (Lemma~\ref{lem:auto}(ii)).

\begin{problem}\label{prob:equal}
Characterise the connected graphs $G$ with $\smob{G} = \svSpan{G}$, and those with $\smob{G} = \diam(G)$.
\end{problem}

A graph with $\smob{G} = \diam(G)$ is self-centred by Proposition~\ref{prop:basic}, so the second part asks for the self-centred graphs in the class of Problem~\ref{prob:rad}. The corresponding questions for the other two sets of rules, that is, when $\dmob{G} = \dvSpan{G}$ and when $\cmob{G} = \cvSpan{G}$, are open as well.

\begin{problem}\label{prob:rules}
Characterise the connected graphs $G$ in each of the following three classes: those with $\dmob{G} = \smob{G}$, those with $\cmob{G} = \smob{G}$, and those with
\[
\smob{G} > \max\{\dmob{G}, \cmob{G}\}.
\]
\end{problem}

The paper contains examples for each class. Paths and odd cycles belong to the first two classes (Corollary~\ref{cor:paths} and Proposition~\ref{prop:cycles}). Even cycles and the hypercubes $Q_k$ with $k \ge 2$ belong to the first class and not to the second (Propositions~\ref{prop:cycles} and~\ref{prop:cube}), and the sunlet graphs $C_n \circ K_1$ with $n$ odd belong to the second class and not to the first (Proposition~\ref{prop:sunletactive}). The graph $G_9$ of Proposition~\ref{prop:G9} belongs to the third class, and by Remark~\ref{rem:conjecture} no graph of smaller order does. Together with Problem~\ref{prob:rad}, the first two classes describe the graphs with $\dmob{G} = \rad(G)$ and those with $\cmob{G} = \rad(G)$, because each of these equalities holds exactly when $\smob{G} = \rad(G)$ and the respective mobile span is equal to $\smob{G}$.

\begin{problem}\label{prob:one}
Characterise the connected graphs $G$ with $\cmob{G} = 1$, and those with $\dmob{G} = 1$.
\end{problem}

Theorem~\ref{thm:one} characterises the graphs with mobile strong span $1$ as the graphs of radius $1$. For the other two mobile spans radius $1$ is sufficient, by Proposition~\ref{prop:basic} and Corollary~\ref{cor:sandwich}(iii), but not necessary: $\cmob{C_4} = 1$ and $\dmob{C_3 \circ K_1} = 1$, although both graphs have radius $2$ (Proposition~\ref{prop:multipartite} and Example~\ref{ex:net}).

Finally, the definition of the mobile spans extends in two directions that we do not pursue here. One may require that every edge be traversed by at least one player, in analogy with the edge spans of \cite{banic-2023-span, subasic-2025-relation}. This gives \emph{mobile edge spans}. One may also consider more than two players who keep pairwise distance at least $d$ while every vertex is visited by at least one of them, and ask for the largest number of players for a given $d$. For the completely mobile version, in which every player visits every vertex, this largest number is the $d$-capacity introduced in \cite{grasic-2026-capacities} (see also \cite{grasic-2026-cap1}).

\section*{Acknowledgments} 
Andrej Taranenko acknowledges the financial support from the Slovenian Research and Innovation Agency (research core funding No. P1-0297, projects N1-0285 and N1-0431).

\section*{Declaration of generative AI and AI-assisted technologies}

During the preparation of this work the author used Claude Opus~5.5 (Anthropic, accessed in December 2026) to write and run the program for the computational result reported in Remark~\ref{rem:conjecture}. The author reviewed the program and its output and takes full responsibility for the content of the paper. The same tool was used to improve the language and the presentation of the manuscript. 

\section*{Declaration of interests}
 
The author declares that they have no conflict of interest. 

\section*{Data availability}
 
This manuscript has no associated data.

\bibliographystyle{abbrvnat}
\bibliography{arxiv}

@article{banic-2023-span,
    title      = {Span of a Graph: Keeping the Safety Distance},
    author     = {Iztok Banič and Andrej Taranenko},
    url        = {http://dmtcs.episciences.org/9859},
    doi        = {10.46298/dmtcs.9859},
    journal    = {Discrete Math. Theor. Comput. Sci.},
    issn       = {1365-8050},
    volume     = {25},
    number     = {1},
    note       = {Art. no.~8},
    issuetitle = {Graph Theory},
    eid        = 8,
    year       = {2023},
    month      = {Mar},
}

@article{camacho-2025-model,
  author  = {Camacho Campos, Carlos and Camacho Moreno, Jos\'{e} Carlos and Kuziak, Dorota and Raza, Zahid and Yero, Ismael G.},
  journal = {PLOS ONE},
    publisher = {Public Library of Science},
    title = {A model of mobile robots in networks with resolvability properties},
    year = {2025},
    month = {06},
    volume = {20},
    url = {https://doi.org/10.1371/journal.pone.0325565},
    pages = {1-17},
    number = {6},
    doi = {10.1371/journal.pone.0325565}
}

@misc{camacho-2026-completely,
  author        = {Camacho Moreno, Jos\'{e} C. and Kuziak, Dorota and Shallcross, Ethan and Tuite, James and Yero, Ismael G.},
  title         = {Completely mobile robots in graphs with a resolving property},
  year          = {2026},
  eprint        = {2610.13339},
  archiveprefix = {arXiv},
  primaryclass  = {math.CO},
  note          = {arXiv:2610.13339},
  url           = {https://arxiv.org/abs/2610.13339}
}

@article{chandran-2025-survey,
  author  = {Chandran S.~V., Ullas and Klav\v{z}ar, Sandi and Tuite, James},
  title   = {The general position problem: a survey},
  journal = {Ars Math. Contemp.},
  year    = {2026},
  doi     = {10.26493/1855-3974.3625.8ef},
  note    = {Published online 2 November 2026}
}

@article{dettlaff-2026-mobile,
  author  = {Dettlaff, Magda and Lema\'{n}ska, Magdalena and Rodr\'{\i}guez-Vel\'{a}zquez, Juan A. and Yero, Ismael G.},
  title   = {Mobile mutual-visibility sets in graphs},
  journal = {Ars Math. Contemp.},
  volume  = {26},
  number  = {1},
  pages   = {\#P1.10},
  year    = {2026},
  doi     = {10.26493/1855-3974.3410.9bc}
}

@article{dravec-2025-span1,
  author  = {Dravec, Tanja and Mikala\v{c}ki, Mirjana and Taranenko, Andrej},
  title   = {Graphs with span 1 and shortest optimal walks},
  journal = {Appl. Math. Comput.},
  volume  = {500},
  pages   = {129433},
  year    = {2025},
  issn    = {0096-3003},
  doi     = {10.1016/j.amc.2025.129433},
  url     = {https://www.sciencedirect.com/science/article/pii/S0096300325001602}

}

@article{erceg-2023-safety,
  author  = {Erceg, Goran and \v{S}uba\v{s}i\'{c}, Aljo\v{s}a and Vojkovi\'{c}, Tanja},
  title   = {Some results on the maximal safety distance in a graph},
  journal = {Filomat},
  volume  = {37},
  number  = {15},
  pages   = {5123--5136},
  year    = {2023},
  doi     = {10.2298/FIL2315123E},
}

@misc{fresan-2026-reconfiguration,
  author        = {Fres\'{a}n-Figueroa, Juli\'{a}n A. and Goldfeder, Il\'{a}n A. and Lozano-Pi\~{n}a, Aldo},
  title         = {Reconfiguration graphs of mutual-visibility sets},
  year          = {2026},
  eprint        = {2610.24324},
  archiveprefix = {arXiv},
  primaryclass  = {math.CO},
  url           = {https://arxiv.org/abs/2610.24324}, 
  note          = {arXiv:2610.24324}
}

@article{godsil-1978-new,
  author  = {Godsil, C. D. and McKay, B. D.},
  title   = {A new graph product and its spectrum},
  journal = {Bull. Austral. Math. Soc.},
  volume  = {18},
  number  = {1},
  pages   = {21--28},
  year    = {1978},
  doi     = {10.1017/S0004972700007760}
}

@misc{grasic-2026-cap1,
  author        = {Gra\v{s}i\v{c}, Mateja and Mouron, Christopher and \v{S}uba\v{s}i\'{c}, Aljo\v{s}a and Taranenko, Andrej and Vojkovi\'{c}, Tanja},
  title         = {Results on {C}artesian $1$-capacity of graphs},
  year          = {2026},
  eprint        = {2606.27070},
  archiveprefix = {arXiv},
  primaryclass  = {math.CO},
  note          = {arXiv:2606.27070},
  url           = {https://arxiv.org/abs/2606.27070}
}

@misc{grasic-2026-capacities,
  author        = {Gra\v{s}i\v{c}, Mateja and Mouron, Christopher and \v{S}uba\v{s}i\'{c}, Aljo\v{s}a and Taranenko, Andrej and Vojkovi\'{c}, Tanja},
  title         = {Span capacities of graphs},
  year          = {2026},
  eprint        = {2605.16852},
  archiveprefix = {arXiv},
  primaryclass  = {math.CO},
  note          = {arXiv:2605.16852},
  url           = {https://arxiv.org/abs/2605.16852}, 
}

@article{grasic-2026-trees,
  author  = {Gra\v{s}i\v{c}, Mateja and Mouron, Christopher and Taranenko, Andrej},
  title   = {The strong vertex span of trees},
  journal = {Commun. Appl. Math. Comput.},
  volume  = {8},
  number  = {3},
  pages   = {1157--1170},
  year    = {2026},
  doi     = {10.1007/s42967-025-00494-2}
}

@book{hammack-2011-handbook,
  author    = {Hammack, Richard and Imrich, Wilfried and Klav\v{z}ar, Sandi},
  title     = {Handbook of Product Graphs},
  edition   = {2nd},
  publisher = {CRC Press},
  address   = {Boca Raton},
  year      = {2011}, 
  doi       = {10.1201/b10959}
}

@article{klavzar-2023-traversing,
  author  = {Klav\v{z}ar, Sandi and Krishnakumar, Aditi and Tuite, James and Yero, Ismael G.},
  title   = {Traversing a graph in general position},
  journal = {Bull. Aust. Math. Soc.},
  volume  = {108},
  number  = {3},
  year    = {2023},
  pages   = {353--365},
  doi     = {10.1017/S0004972723000102}
}

@article{klavzar-2025-moving,
  author  = {Klav\v{z}ar, Sandi and Krishnakumar, Aditi and Kuziak, Dorota and Shallcross, Ethan and Tuite, James and Yero, Ismael G.},
  title   = {Moving through {C}artesian products, coronas and joins in general position},
  journal = {Discrete Appl. Math.},
  volume  = {379},
  year    = {2026},
  pages   = {768--780},
  issn    = {0166-218X},
  doi     = {10.1016/j.dam.2025.10.041},
  url     = {https://www.sciencedirect.com/science/article/pii/S0166218X25006183},
}

@article{lelek-1964-disjoint,
  author  = {Lelek, Andrew},
  title   = {Disjoint mappings and the span of spaces},
  journal = {Fund. Math.},
  volume  = {55},
  number  = {3},
  pages   = {199--214},
  year    = {1964},
  doi     = {10.4064/fm-55-3-199-214}
}

@article{mckay-2014-practical,
  author  = {McKay, Brendan D. and Piperno, Adolfo},
  title   = {Practical graph isomorphism, {II}},
  journal = {J. Symbolic Comput.},
  volume  = {60},
  year    = {2014},
  pages   = {94--112},
  issn    = {0747-7171},
  doi     = {10.1016/j.jsc.2013.09.003},
  url     = {https://www.sciencedirect.com/science/article/pii/S0747717113001193},
}

@misc{shallcross-2025-mobile,
  author        = {Shallcross, Ethan and Tuite, James and Evans, Aoise and Krishnakumar, Aditi and Boshar, Sumaiyah},
  title         = {Solution to some conjectures on mobile position problems},
  year          = {2025},
  eprint        = {2507.16622},
  archiveprefix = {arXiv},
  primaryclass  = {math.CO},
  note          = {arXiv:2507.16622},
  url           = {https://arxiv.org/abs/2507.16622}, 
}

@misc{shallcross-2026-torus,
  author        = {Shallcross, Ethan and Tuite, James and Vesel, Aleksander},
  title         = {Mobile general position for torus and cylinder graphs},
  year          = {2026},
  eprint        = {2611.41282},
  archiveprefix = {arXiv},
  primaryclass  = {math.CO},
  note          = {arXiv:2611.41282},
  url           = {https://arxiv.org/abs/2611.41282}, 
}

@misc{subasic-2025-relation,
      author  = {\v{S}uba\v{s}i\'{c}, Aljo\v{s}a and Vojkovi\'{c}, Tanja},
      title   = {Relations between edge spans of a graph},
      year={2025},
      eprint={2306.06714},
      archivePrefix={arXiv},
      primaryClass={math.CO},
      url={https://arxiv.org/abs/2306.06714}, 
      note={arXiv:2306.06714}
}

\end{document}